\documentclass[11pt,reqno]{amsart}
\usepackage[letterpaper,margin=1in]{geometry}
\usepackage[T1]{fontenc}
\usepackage{lmodern,microtype,mathtools,amssymb,amsthm,enumitem,booktabs,etoolbox,tikz}
\usepackage{float}
\usepackage{xcolor}
\usepackage[hidelinks]{hyperref}
\usetikzlibrary{fit,backgrounds}
\tikzset{
 exvertex/.style={circle,fill=black,inner sep=2pt},
 invertex/.style={circle,draw=black,fill=white,line width=.65pt,inner sep=2.1pt},
 excover/.style={line width=.6pt},
 erelation/.style={line width=.65pt,dashed},
 balanced/.style={draw=red,rounded corners=5pt,line width=.65pt}
}
\hypersetup{pdftitle={A combinatorial index formula for type A Lie poset algebras of arbitrary height},pdfauthor={Vincent E. Coll, Jr.},pdfsubject={}}
\newlength{\resultpreskip}
\newlength{\resultpostskip}
\makeatletter
\def\thm@space@setup{%
 \thm@preskip=\resultpreskip
 \thm@postskip=\resultpostskip
}
\apptocmd{\th@remark}{%
 \thm@preskip=\resultpreskip
 \thm@postskip=\resultpostskip
}{}{\PackageError{index-format}{Remark spacing patch failed}{}}
\renewenvironment{proof}[1][\proofname]{\par
 \pushQED{\qed}%
 \normalfont\topsep6pt plus 2pt minus 1pt\relax
 \trivlist\@topsepadd=\resultpostskip
 \item[\hskip\labelsep\itshape #1\@addpunct{.}]\ignorespaces
}{\popQED\endtrivlist\@endpefalse}
\makeatother
\numberwithin{equation}{section}
\newtheorem{theorem}{Theorem}[section]

\newtheorem{lemma}[theorem]{Lemma}
\newtheorem{corollary}[theorem]{Corollary}
\theoremstyle{definition}
\newtheorem{definition}[theorem]{Definition}
\newtheoremstyle{boldexample}{\resultpreskip}{\resultpostskip}{\normalfont}{}{\bfseries}{.}{.5em}{\thmname{#1}\thmnumber{ #2}\thmnote{ (#3)}}
\theoremstyle{boldexample}
\newtheorem{example}[theorem]{Example}
\theoremstyle{remark}
\newtheorem{remark}[theorem]{Remark}
\newcommand{\ind}{\operatorname{ind}}
\newcommand{\Rel}{\operatorname{Rel}}
\newcommand{\Span}{\operatorname{span}}
\newcommand{\corank}{\operatorname{corank}}
\newcommand{\g}{\mathfrak g}
\newcommand{\h}{\mathfrak h}
\newcommand{\n}{\mathfrak n}
\newcommand{\kk}{\Bbbk}
\newcommand{\calB}{\mathcal B}
\newcommand{\gen}{\operatorname{gen}}
\setlist{topsep=4pt,itemsep=3pt,parsep=0pt,leftmargin=1.8em}
\title[Type A Lie poset algebras of arbitrary height]{A combinatorial index formula for type A Lie poset algebras of arbitrary height}
\author{Vincent E. Coll, Jr.}
\date{}
\makeatletter
\renewcommand\subsection{\@startsection{subsection}{2}\z@
 {1.4\baselineskip plus .2\baselineskip minus .1\baselineskip}
 {.5\baselineskip}{\normalfont\bfseries}}
\renewcommand\subsubsection{\@startsection{subsubsection}{3}\z@
 {1.15\baselineskip plus .2\baselineskip minus .1\baselineskip}
 {.45\baselineskip}{\normalfont\bfseries}}
\let\@adminfootnotes\@empty
\def\@setauthors{%
 \begingroup\centering\footnotesize
 \vskip16pt\MakeUppercase{\authors}\par\vskip6pt
 Department of Mathematics, Lehigh University\par
 Chandler--Ullmann Hall, 17 Memorial Drive East\par
 Bethlehem, PA 18015, USA\par
 Corresponding author: \href{mailto:vec208@lehigh.edu}{vec208@lehigh.edu}\par
 ORCID: \href{https://orcid.org/0000-0002-5775-5522}{0000-0002-5775-5522}\par
 \endgroup\vskip12pt
 \begingroup\footnotesize
 \noindent\textit{2020 Mathematics Subject Classification.}\enspace\@subjclass.\par\vskip3pt
 \noindent\textit{Keywords.}\enspace\@keywords.\par
 \endgroup\vskip12pt
}
\makeatother
\begin{document}
\begin{abstract}
We give a combinatorial formula for the index of the type A Lie poset algebra of every nonempty finite poset, without a restriction on height. Besides the numbers of vertices and strict relations, the formula uses the predecessor and successor counts at each vertex and a family of connected subsets. A subset belongs to this family when each of its vertices has equally many predecessors and successors outside the subset. Every qualifying subset is counted, including singletons and nested subsets. We prove that this family is laminar, meaning that any two of its members are disjoint or one contains the other, and has at most as many members as the poset has vertices. The proof of the index formula begins with elementary reductions of the Kirillov form, retains the resulting central cocycle, and converts a terminating signed recursion into the stated subset count. We recover the known formula in height at most two and give specializations and examples in higher height.
\end{abstract}
\maketitle

\section{Introduction and the main theorem}

For Lie algebras defined by a finite poset, the index connects a question about matrices with the combinatorics of the order. The index of a finite-dimensional Lie algebra is the smallest dimension of a coadjoint stabilizer. For a nonempty finite poset $P$, the type A Lie poset algebra $\g_A(P)$ consists of trace-zero matrices whose only permitted nonzero off-diagonal entries are in positions $(x,y)$ with $x<y$ in $P$.

In 2021, Coll and Mayers gave an explicit formula for the type A index when the poset has height at most two \cite[Theorems~2 and~9]{CM}. For connected posets of arbitrary height, they also reduced the index calculation to the corank of a residual matrix block \cite[arXiv version, Remark~2 and Appendix~A]{CM}. The present paper continues that calculation: we express the remaining corank combinatorially and obtain an index formula for every nonempty finite poset, without a height restriction. Our proof is self-contained and recovers the height-at-most-two formula.

The new combinatorial term counts connected balanced subsets. Write $d_P(q)$ and $u_P(q)$ for the strict predecessor and successor counts and $\Rel(P)$ for the strict relations. Let $B(P)$ count all nonempty connected subsets $S$ for which every vertex of $S$ has equally many predecessors and successors outside $S$. We call these subsets balanced. Each is counted once, including singletons and subsets contained in larger ones; Figure~\ref{fig:balance} illustrates the nested case. Theorem~\ref{thm:main} gives the full-incidence and trace-zero index formulas in terms of $B(P)$, the vertex and relation counts, and the predecessor and successor counts. It also shows that the family of connected balanced subsets is laminar: any two members are disjoint or one contains the other.

A separate comparison describes the effect of adjoining diagonal matrices. The strictly upper triangular Lie poset algebra $\g^\prec(P)$ consists of matrices whose only permitted nonzero entries are in positions $(x,y)$ with $x<y$ in $P$. Coll, Mayers, and Russoniello proved that $\ind\g^\prec(P)=\sum_{q\in P}|d_P(q)-u_P(q)|-|\Rel(P)|$, without a height restriction \cite[Theorem~4]{CMR}. Since $\g_A(P)$ contains these matrices together with all diagonal matrices of trace zero, our formula gives the change in index as
\[
 \ind\g_A(P)-\ind\g^\prec(P)=-|P|+2B(P)-1.
\]
Section~\ref{sec:priorcomparison} derives this comparison with the nilpotent index.

\subsection{The main theorem}
Work over a field of characteristic zero. For a finite poset $P$, write $\Rel(P)$ for its strict relations and $d_P(q)$ and $u_P(q)$ for the numbers of strict predecessors and strict successors of $q$. These counts include all comparabilities, not only covers. A subset is connected when its comparability graph, with edges between distinct comparable vertices, is connected. Write $\g(P)$ for the full incidence Lie algebra and $\g_A(P)$ for its trace-zero type A subalgebra; their matrix definitions are recalled in Section~\ref{sec:prelim}.

\begin{definition}\label{def:balanced}
A nonempty subset $S\subseteq P$ is \emph{balanced in $P$} if
\begin{equation}\label{eq:balance}
 d_S(q)-u_S(q)=d_P(q)-u_P(q)\qquad(q\in S).
\end{equation}
Equivalently, $q$ has equally many strict predecessors and strict successors in $P\setminus S$. Let $\calB(P)$ be the family of balanced subsets with connected comparability graph, and let $B(P)=|\calB(P)|$. Set $B(\varnothing)=0$.
\end{definition}
Every connected component of $P$ belongs to $\calB(P)$. A singleton $\{q\}$ belongs precisely when $d_P(q)=u_P(q)$.

\begin{figure}[H]
\centering
\begin{tikzpicture}[every node/.style={font=\small}, vertex/.style={circle,fill=black,inner sep=1.9pt}, cover/.style={line width=.55pt}]
\begin{scope}
 \node[anchor=west,font=\small\bfseries] at (-.6,3.85) {(a) All three balanced subsets};
 \foreach \i in {1,...,6}{\node[vertex,label={[xshift=-5mm]left:$\i$}] (c\i) at (0,{.62*(\i-1)}) {};}
 \foreach \i [evaluate=\i as \j using int(\i+1)] in {1,...,5}{\draw[cover] (c\i)--(c\j);}
 \begin{scope}[on background layer]
  \node[draw=gray,rounded corners=6pt,fit=(c1)(c6),inner xsep=12pt,inner ysep=7pt] (s0) {};
  \node[draw=red,rounded corners=5pt,fit=(c2)(c5),inner xsep=8pt,inner ysep=6pt] (s1) {};
  \node[draw=red,rounded corners=4pt,fit=(c3)(c4),inner xsep=4pt,inner ysep=5pt] (s2) {};
 \end{scope}
 \node[anchor=west,align=left] at (1.0,3.15) {$S_0=C_6$\\outside counts $(0,0)$};
 \node[anchor=west,align=left] at (1.0,2.05) {$S_1=\{2,3,4,5\}$\\outside counts $(1,1)$};
 \node[anchor=west,align=left] at (1.0,.95) {$S_2=\{3,4\}$\\outside counts $(2,2)$};
 \draw[gray,line width=.4pt] (s0.north east)--(.85,3.35);
 \draw[red,line width=.4pt] (s1.north east)--(.85,2.25);
 \draw[red,line width=.4pt] (s2.south east)--(.85,1.15);
 \node[anchor=west] at (-.6,-.7) {$S_2\subset S_1\subset S_0$,\quad $B(C_6)=3$};
\end{scope}
\begin{scope}[xshift=8cm]
 \node[anchor=west,font=\small\bfseries] at (-.6,3.85) {(b) A connected subset excluded};
 \foreach \i in {1,...,6}{\node[vertex,label={[xshift=-3mm]left:$\i$}] (t\i) at (0,{.62*(\i-1)}) {};}
 \foreach \i [evaluate=\i as \j using int(\i+1)] in {1,...,5}{\draw[cover] (t\i)--(t\j);}
 \begin{scope}[on background layer]
  \node[draw=black,dashed,rounded corners=5pt,fit=(t2)(t4),inner xsep=7pt,inner ysep=6pt] {};
 \end{scope}
 \node[anchor=west,align=left] at (.75,2.85) {$\{5,6\}$\\two outside successors};
 \node[anchor=west,align=left] at (.75,1.25) {$T=\{2,3,4\}$\\outside counts $(1,2)$};
 \node[anchor=west,align=left] at (.75,0) {$\{1\}$\\one outside predecessor};
 \node[anchor=west] at (-.6,-.7) {$1\ne2$,\quad $T\notin\calB(C_6)$};
\end{scope}
\end{tikzpicture}
\caption{Balanced subsets in the Hasse diagram of $C_6$, ordered upwards. Each pair counts all strict predecessors and successors outside the outlined subset, for every vertex in that subset. The left panel shows all three members of $\calB(C_6)$, nested one inside another. This is a laminar family: any two members are disjoint or nested. The dashed subset on the right is connected but not balanced. See Example~\ref{ex:chains} for the index calculation.}
\label{fig:balance}
\end{figure}
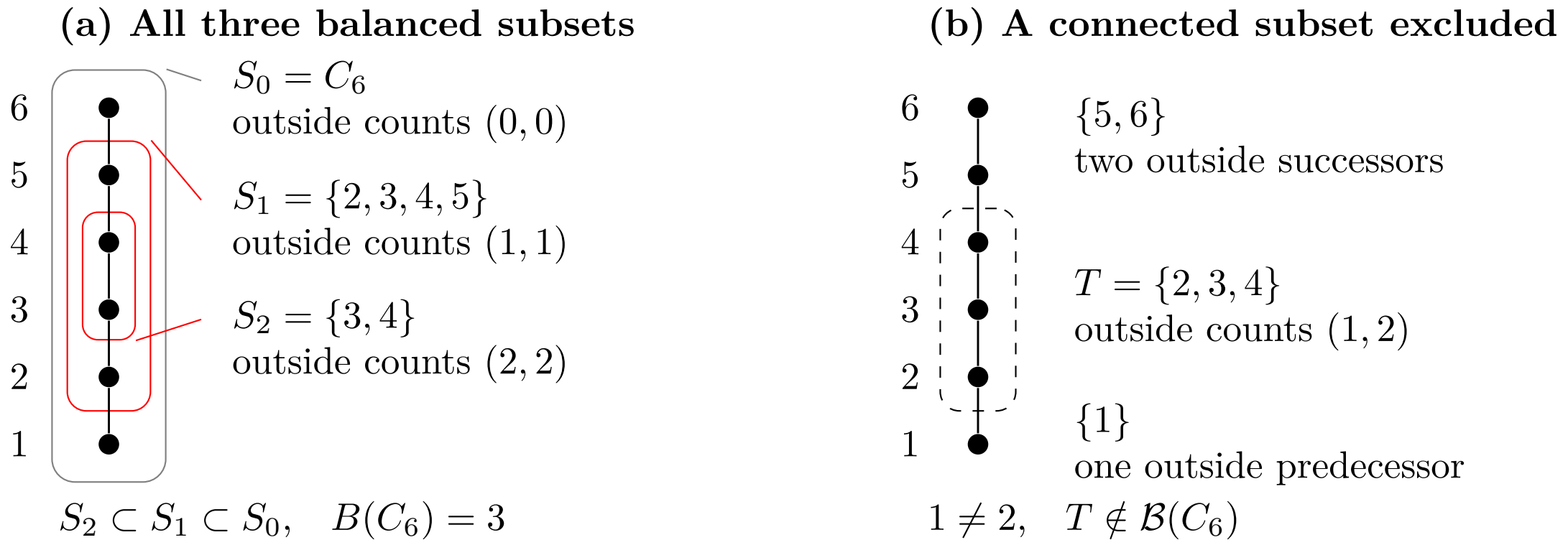

For the chain $C_6=\{1<\cdots<6\}$, Figure~\ref{fig:balance} shows all three balanced subsets and one connected subset that fails the balance condition.

The following height-independent index formula is our main result.

\begin{theorem}\label{thm:main}
For every finite poset $P$,
\begin{equation}\label{eq:fullmain}
 \ind\g(P)=\sum_{q\in P}|d_P(q)-u_P(q)|-|P|-|\Rel(P)|+2B(P).
\end{equation}
Consequently, for every nonempty finite poset $P$,
\begin{equation}\label{eq:main}
 \ind\g_A(P)=\sum_{q\in P}|d_P(q)-u_P(q)|-|P|-|\Rel(P)|+2B(P)-1.
\end{equation}
The family $\calB(P)$ is laminar: any two members are disjoint or one contains the other. If $z_P$ is the number of vertices with $d_P(q)=u_P(q)$, then
\begin{equation}\label{eq:bound}
 2B(P)-z_P\leq |P|,\qquad
 B(P)\leq\left\lfloor\frac{|P|+z_P}{2}\right\rfloor\leq |P|.
\end{equation}
\end{theorem}

To apply \eqref{eq:main}, count the vertices and strict relations and compute $d_P(q)$ and $u_P(q)$ at each vertex. Then test the nonempty connected subsets for balance and count every one that passes. Insert this count as $B(P)$. This direct procedure may require testing many subsets; it requires no matrix reduction.

For the chain $C_6$ in Figure~\ref{fig:balance}, the absolute predecessor--successor differences sum to $18$, and there are $15$ strict relations. Its strictly upper triangular index is therefore $18-15=3$. The three balanced subsets give the correction $-6+2\cdot3-1=-1$, so the type A index is $3-1=2$.

\subsection{How the proof gives the correction}
We reduce the Kirillov matrix, whose entries are brackets of basis vectors evaluated by a linear functional. The proof tracks its rank and then expresses the result through balanced subsets.
\begin{enumerate}[label=\arabic*.]
\item First remove the minimal and maximal vertices. Section~\ref{sec:recursion} computes their contribution to the full-incidence index. Each remaining vertex receives a signed count: the number of removed minimal predecessors minus the number of removed maximal successors.
\item A negative count permits removal when its absolute value exceeds the current predecessor count; a positive count permits removal when it exceeds the current successor count. Remove all eligible vertices at once; at least one exists whenever the signed vector is nonzero. Removing a predecessor adds one to a retained vertex's signed count, and removing a successor subtracts one. Repeat until all signed counts are zero. Section~\ref{sec:recursion} proves the change in index at each step, retaining the changes that matrix elimination makes to the remaining entries.
\item When all signed counts are zero, count the connected components of the remaining poset and repeat the procedure there, stopping when no vertices remain. Section~\ref{sec:balancedproof} proves that these components, together with the original components, are exactly the connected balanced subsets. Thus the component counts total $B(P)$, including nested subsets, and give the term $2B(P)$ in the index.
\end{enumerate}
Figure~\ref{fig:reduction} is followed by a complete calculation of the signed recursion. Section~\ref{sec:special} applies the formula at heights two through five.

\section{Preliminaries}\label{sec:prelim}
Throughout, $\kk$ is a field of characteristic zero and all posets are finite. Every subset carries the induced order. Write $C_P$ for the number of connected components of the comparability graph of $P$, and put
\[
 E=\min(P)\cup\max(P),\qquad I=P\setminus E.
\]
An isolated vertex occurs once in $E$. The height of a nonempty poset is the maximum number of strict steps in a chain.

\begin{example}[A running family of induced posets]\label{ex:running}
We will use the same eight-vertex poset throughout the specializations. Define $P_5$ by its successive layers
\[
 \{a\}<\{r\}<\{p,q\}<\{s,t\}<\{z\}<\{c\}.
\]
Every vertex in an earlier layer lies below every vertex in a later layer; vertices in the same layer are incomparable. Thus, for example, $p<s$ and $p<t$, while $p$ and $q$ are incomparable. The subscript records the height. Form induced subposets by successive deletion:
\[
 P_4=P_5\setminus\{r\},\qquad
 P_3=P_4\setminus\{z\},\qquad
 P_2=P_3\setminus\{s,t\}.
\]
All remaining comparisons are inherited, including those formerly obtained by transitivity through a deleted vertex. Thus $a<p$ becomes a cover in $P_4$, and $p<c$ becomes a cover in $P_2$. See Figure~\ref{fig:runningfamily}.
\begin{figure}[H]
\centering
\begin{tikzpicture}[every node/.style={font=\small}]
\begin{scope}[xshift=0.0cm]
\node[font=\small\bfseries] at (0,4.15) {$P_5$: height 5};
\node[exvertex,label=below:$a$] (f5a) at (0,0.0) {};
\node[invertex,label=left:$r$] (f5r) at (0,0.65) {};
\node[invertex,label=left:$p$] (f5p) at (-0.62,1.3) {};
\node[invertex,label=right:$q$] (f5q) at (0.62,1.3) {};
\node[invertex,label=left:$s$] (f5s) at (-0.62,1.9500000000000002) {};
\node[invertex,label=right:$t$] (f5t) at (0.62,1.9500000000000002) {};
\node[invertex,label=left:$z$] (f5z) at (0,2.6) {};
\node[exvertex,label=above:$c$] (f5c) at (0,3.25) {};
\draw[excover] (f5a)--(f5r);
\draw[excover] (f5r)--(f5p);
\draw[excover] (f5r)--(f5q);
\draw[excover] (f5p)--(f5s);
\draw[excover] (f5p)--(f5t);
\draw[excover] (f5q)--(f5t);
\draw[excover] (f5s)--(f5z);
\draw[excover] (f5t)--(f5z);
\draw[excover] (f5z)--(f5c);
\draw[excover,preaction={draw=white,line width=2.6pt}] (f5q)--(f5s);
\begin{scope}[on background layer]
\node[balanced,fit=(f5r)(f5p)(f5q)(f5s)(f5t)(f5z),inner xsep=18pt,inner ysep=8pt] {};
\node[balanced,dashed,fit=(f5p)(f5q)(f5s)(f5t),inner xsep=12pt,inner ysep=5pt] {};
\end{scope}
\node at (0,-.55) {eight vertices};
\end{scope}
\begin{scope}[xshift=3.2cm]
\node[font=\small\bfseries] at (0,4.15) {$P_4$: height 4};
\node[exvertex,label=below:$a$] (f4a) at (0,0.0) {};
\node[invertex,label=left:$p$] (f4p) at (-0.62,0.65) {};
\node[invertex,label=right:$q$] (f4q) at (0.62,0.65) {};
\node[invertex,label=left:$s$] (f4s) at (-0.62,1.3) {};
\node[invertex,label=right:$t$] (f4t) at (0.62,1.3) {};
\node[invertex,label=left:$z$] (f4z) at (0,1.9500000000000002) {};
\node[exvertex,label=above:$c$] (f4c) at (0,2.6) {};
\draw[excover] (f4p)--(f4s);
\draw[excover] (f4a)--(f4p);
\draw[excover] (f4z)--(f4c);
\draw[excover] (f4q)--(f4t);
\draw[excover] (f4t)--(f4z);
\draw[excover] (f4a)--(f4q);
\draw[excover] (f4s)--(f4z);
\draw[excover] (f4p)--(f4t);
\draw[excover,preaction={draw=white,line width=2.6pt}] (f4q)--(f4s);
\begin{scope}[on background layer]
\node[balanced,fit=(f4p)(f4q)(f4s)(f4t)(f4z),inner xsep=18pt,inner ysep=8pt] {};
\end{scope}
\node at (0,-.55) {delete $r$};
\end{scope}
\begin{scope}[xshift=6.4cm]
\node[font=\small\bfseries] at (0,4.15) {$P_3$: height 3};
\node[exvertex,label=below:$a$] (f3a) at (0,0.0) {};
\node[invertex,label=left:$p$] (f3p) at (-0.62,0.65) {};
\node[invertex,label=right:$q$] (f3q) at (0.62,0.65) {};
\node[invertex,label=left:$s$] (f3s) at (-0.62,1.3) {};
\node[invertex,label=right:$t$] (f3t) at (0.62,1.3) {};
\node[exvertex,label=above:$c$] (f3c) at (0,1.9500000000000002) {};
\draw[excover] (f3p)--(f3s);
\draw[excover] (f3a)--(f3p);
\draw[excover] (f3q)--(f3t);
\draw[excover] (f3t)--(f3c);
\draw[excover] (f3s)--(f3c);
\draw[excover] (f3a)--(f3q);
\draw[excover] (f3p)--(f3t);
\draw[excover,preaction={draw=white,line width=2.6pt}] (f3q)--(f3s);
\begin{scope}[on background layer]
\node[balanced,fit=(f3p)(f3q)(f3s)(f3t),inner xsep=18pt,inner ysep=8pt] {};
\end{scope}
\node at (0,-.55) {then delete $z$};
\end{scope}
\begin{scope}[xshift=9.600000000000001cm]
\node[font=\small\bfseries] at (0,4.15) {$P_2$: height 2};
\node[exvertex,label=below:$a$] (f2a) at (0,0.0) {};
\node[invertex,label={[xshift=-2mm]left:$p$}] (f2p) at (-0.62,0.65) {};
\node[invertex,label={[xshift=2mm]right:$q$}] (f2q) at (0.62,0.65) {};
\node[exvertex,label=above:$c$] (f2c) at (0,1.3) {};
\draw[excover] (f2a)--(f2p);
\draw[excover] (f2p)--(f2c);
\draw[excover] (f2q)--(f2c);
\draw[excover] (f2a)--(f2q);
\begin{scope}[on background layer]
\draw[red,line width=.65pt] (f2p) circle[radius=6pt];
\draw[red,line width=.65pt] (f2q) circle[radius=6pt];
\end{scope}
\node at (0,-.55) {then delete $s,t$};
\end{scope}
\end{tikzpicture}
\caption{One poset and three induced subposets. Every panel is its own Hasse diagram, ordered upwards: covers are recomputed after deletion. Filled vertices are extrema; open vertices are internal. Red outlines mark proper connected balanced subsets; the two outlines in $P_5$ are nested. Line crossings without a vertex do not add an element or relation.}
\label{fig:runningfamily}
\end{figure}
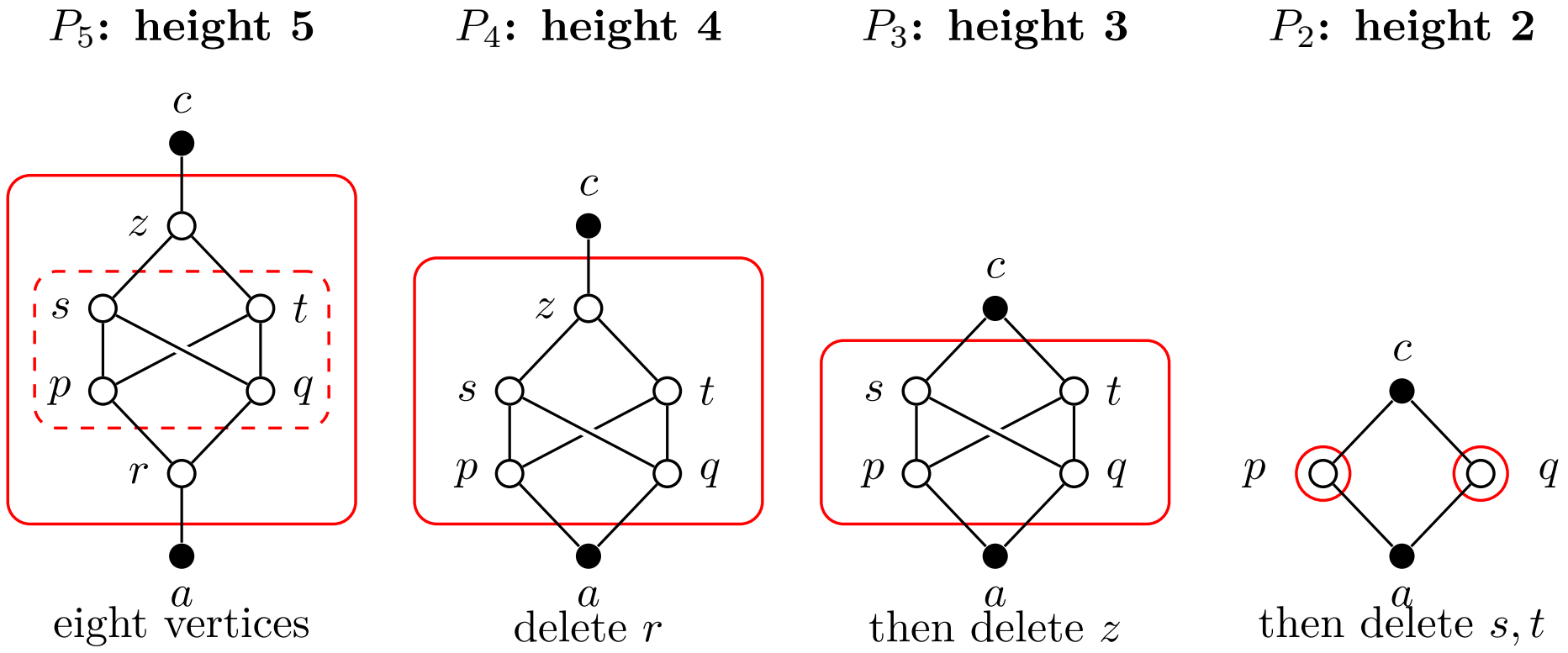
In every panel, $E=\{a,c\}$, $\Rel(E)=\{(a,c)\}$, and $C_P=1$. The internal set changes from $\{r,p,q,s,t,z\}$ to $\{p,q,s,t,z\}$, then to $\{p,q,s,t\}$, and finally to $\{p,q\}$.

For a first degree calculation in $P_5$, the vertex $p$ has predecessors $\{a,r\}$ and successors $\{s,t,z,c\}$, so $(d_{P_5}(p),u_{P_5}(p))=(2,4)$. Within $S=\{p,q,s,t\}$, its counts are $(0,2)$; both differences are $-2$. Every vertex of $S$ has outside predecessors $\{a,r\}$ and outside successors $\{z,c\}$. The larger internal set $I$ has only $a$ below it and $c$ above it. Both $S$ and $I$ are balanced. This is the nesting shown by the two outlines in the first panel. We will count every term of the index formula on these four posets in Section~\ref{sec:special}.
\end{example}

The full incidence Lie algebra $\g(P)$ has basis $E_{xy}$, $x\leq y$, and bracket
\begin{equation}\label{eq:units}
 [E_{xy},E_{uv}]=\delta_{yu}E_{xv}-\delta_{vx}E_{uy}.
\end{equation}
Its trace-zero subalgebra, the type A Lie poset algebra, is denoted by $\g_A(P)$. If $P$ is nonempty, then
\begin{equation}\label{eq:trace}
 \g(P)=\g_A(P)\oplus\kk\mathbf1,
 \qquad \ind\g_A(P)=\ind\g(P)-1.
\end{equation}
Here $\mathbf1=\sum_{q\in P}E_{qq}$, and characteristic zero permits the splitting. The index of the zero algebra is zero. We will first compute $\ind\g(P)$ and then apply \eqref{eq:trace}.

\section{A signed reduction of the Kirillov form}\label{sec:recursion}

For a finite-dimensional Lie algebra $\mathfrak a$ and $f\in\mathfrak a^*$, the Kirillov form is $B_f(a,b)=f([a,b])$. Its generic corank is $\ind\mathfrak a$. We may compute over a rational-function field in generic functional coordinates: this does not change generic matrix rank. We will repeatedly use the following elementary fact. If finitely many rank conditions each have a nonzero minor, then their product is a nonzero polynomial, so all conditions hold simultaneously on a nonempty open set. The matrices involved may share coordinates.

\subsection{The combinatorial recursion}
We state the removal rule before deriving it from the Kirillov form. The function $F$ will give the full incidence index. The auxiliary function $J$ takes a poset with an integer assigned to each vertex. Initially, this integer counts minimal predecessors minus maximal successors in the original poset.

\begin{figure}[H]
\centering
\begin{tikzpicture}[every node/.style={font=\small}, vertex/.style={circle,fill=black,inner sep=1.9pt}, cover/.style={line width=.55pt}]
\begin{scope}
 \node[anchor=west,font=\small\bfseries] at (-.8,3.15) {Before the signed step};
 \node[vertex,label=below left:{$x\;(-1)$}] (rx) at (0,0) {};
 \node[vertex,label=below right:{$p\;(1)$}] (rp) at (1.6,0) {};
 \node[vertex,label=left:{$y\;(0)$}] (ry) at (0,1.1) {};
 \node[vertex,label=right:{$q\;(1)$}] (rq) at (1.6,1.1) {};
 \node[vertex,label=above:{$z\;(1)$}] (rz) at (.8,2.2) {};
 \foreach \a/\b in {rx/ry,ry/rz,rp/rq,rq/rz}{\draw[cover] (\a)--(\b);}
 \begin{scope}[on background layer]
  \node[draw,dashed,circle,fit=(rx),inner sep=4pt] {};
  \node[draw,dashed,circle,fit=(rz),inner sep=4pt] {};
 \end{scope}
\end{scope}
\draw[->,line width=.65pt] (3.2,1.1)--(6.4,1.1);
\node[align=center] at (4.8,1.65) {$X=\{x\}$, $Y=\{z\}$};
\node[align=center] at (4.8,.55) {apply \eqref{eq:kprime}};
\begin{scope}[xshift=8.4cm]
 \node[anchor=west,font=\small\bfseries] at (-1.1,3.15) {After the signed step};
 \node[vertex,label={[xshift=3mm]right:{$p\;(0)$}}] (kp) at (1.4,.25) {};
 \node[vertex,label={[xshift=3mm]right:{$q\;(0)$}}] (kq) at (1.4,1.9) {};
 \node[vertex,label={[xshift=-2mm]left:{$y\;(0)$}}] (ky) at (-.3,1.1) {};
 \draw[cover] (kp)--(kq);
 \begin{scope}[on background layer]
  \node[draw=red,rounded corners=5pt,fit=(kp)(kq),inner xsep=8pt,inner ysep=7pt] {};
  \node[draw=red,circle,fit=(ky),inner sep=5pt] {};
 \end{scope}
 \node at (.6,-.55) {$A=\{p,y,q\}$,\quad $k'=0$};
\end{scope}
\end{tikzpicture}
\caption{A signed removal in the interior of the poset in Example~\ref{ex:nine}. Numbers in parentheses are signed entries. The dashed circles mark the removed vertices $x$ and $z$. The remaining components are $\{p,q\}$ and $\{y\}$, the two proper connected balanced subsets used in that example.}
\label{fig:reduction}
\end{figure}
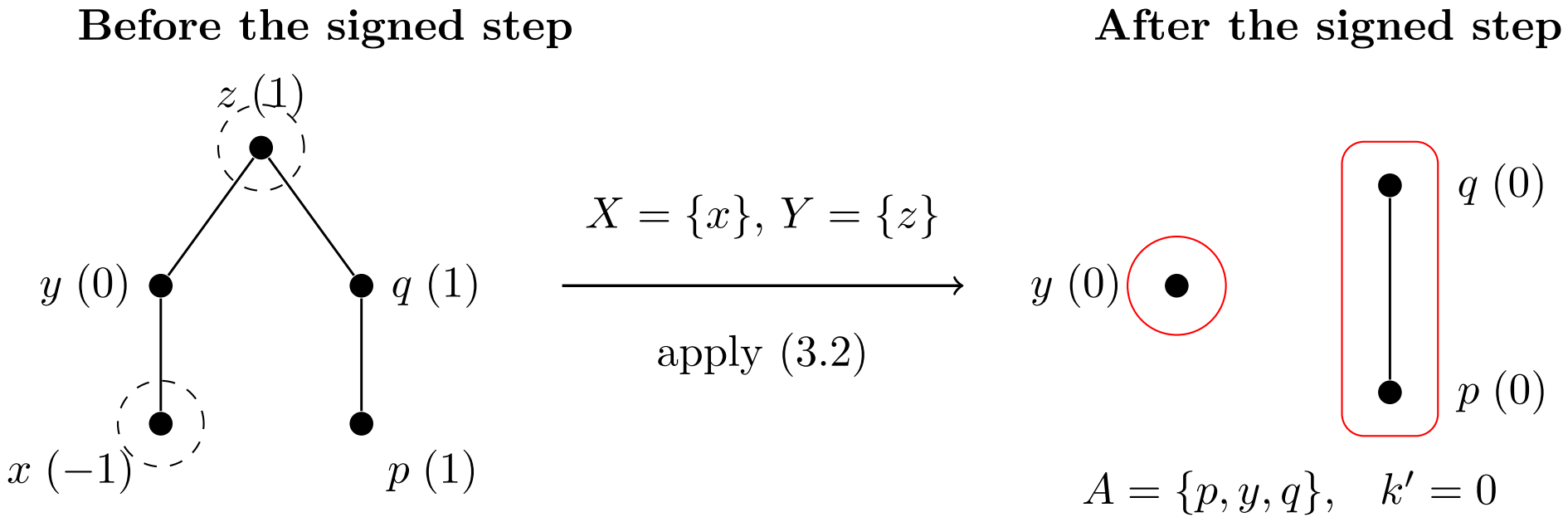

Write $D(Q)=|Q|+|\Rel(Q)|$. Let $k:Q\to\mathbb Z$ be order-nondecreasing. For $k\ne0$, define
\begin{align}
 X&=\{q:k_q<0,\ d_Q(q)<-k_q\},&
 Y&=\{q:k_q>0,\ u_Q(q)<k_q\},\label{eq:XY}\\
 A&=Q\setminus(X\cup Y),&
 e&=|\{(x,y)\in\Rel(Q):x\in X,\ y\in Y\}|.\notag
\end{align}
For $q\in A$, put
\begin{equation}\label{eq:kprime}
 k'_q=k_q+|\{x\in X:x<q\}|-|\{y\in Y:q<y\}|.
\end{equation}
Define $F$ and $J$ mutually by $F(\varnothing)=0$, $J(Q,0)=F(Q)$, and
\begin{align}
 F(P)&=|\Rel(E)|-|E|+2C_P+J(I,\kappa)\quad(P\ne\varnothing),\label{eq:Frec}\\
 \kappa_q&=|\{a\in\min(P):a<q\}|-|\{b\in\max(P):q<b\}|,\notag\\
 J(Q,k)&=\sum_{x\in X}(-k_x-d_Q(x)-1)
          +\sum_{y\in Y}(k_y-u_Q(y)-1)+e+J(A,k')\quad(k\ne0).
 \label{eq:Jrec}
\end{align}
For each member of the running family in Example~\ref{ex:running}, every internal vertex has the single minimal predecessor $a$ and the single maximal successor $c$. Therefore $\kappa_q=1-1=0$ throughout its interior. These examples immediately pass from $J(I,\kappa)$ to $F(I)$. To see a nonzero signed step as well, we use the separate branching example in Figure~\ref{fig:reduction}.

Figure~\ref{fig:reduction} shows one step of the signed recursion for the interior of the branching poset in Example~\ref{ex:nine}. Both removed vertices are extremal in the current poset, and the updated signed vector is zero.

For the branching poset $P$ in Example~\ref{ex:nine}, $|\Rel(E)|=3$, $|E|=4$, and $C_P=1$, so \eqref{eq:Frec} gives $F(P)=1+J(I,\kappa)$. On $I=\{x,p,y,q,z\}$, the integer vector is $(-1,1,0,1,1)$. Only $x$ and $z$ satisfy the strict removal inequalities: $d_I(x)=0<1$ and $u_I(z)=0<1$. In particular, $q$ is retained because $u_I(q)=k_q=1$. The two vertex terms in \eqref{eq:Jrec} are $1-0-1=0$, and the relation $x<z$ gives $e=1$.

After this removal, \eqref{eq:kprime} gives $k'_p=1-1=0$, $k'_y=0+1-1=0$, and $k'_q=1-1=0$. Thus $J(I,\kappa)=1+F(\{p,y,q\})$. The remaining poset is the edge $p<q$ and the isolated vertex $y$; it has no interior, so \eqref{eq:Frec} gives $F(\{p,y,q\})=1-3+2\cdot2=2$. Therefore $F(P)=1+1+2=4$, and the trace-zero index is $4-1=3$.

The vector $\kappa$ is order-nondecreasing: minimal predecessors increase and maximal successors decrease along a relation. The sets $X$ and $Y$ are respectively a downset and an upset. For instance, $p<q\in X$ implies $k_p\leq k_q<0$ and $d_Q(p)<d_Q(q)<-k_q\leq-k_p$. The vector $k'$ is again order-nondecreasing. If $k\ne0$, a negative vertex has a negative minimal predecessor in $X$, or a positive vertex has a positive maximal successor in $Y$. Hence $|A|<|Q|$. A call to $F(P)$ has a smaller interior, and a call $J(Q,0)$ changes only from $J$ to $F$. These rules terminate, for example by the lexicographic measure consisting of vertex number followed by phase, with $J$ assigned phase one and $F$ phase zero.

We now prove that this terminating recursion computes the index. The elimination correction requires a class slightly larger than incidence algebras.

\subsection{Paired incidence modules}
The reduction leads to the following class of Lie algebras. In the incidence-algebra case, $U_q$ is spanned by matrix units $E_{aq}$ from minimal vertices $a$ to $q$, and $V_q$ by matrix units $E_{qb}$ from $q$ to maximal vertices $b$. Their brackets lie in $Z$. Each eliminated nondegenerate pair contributes two to the matrix rank; $k_q$ is the difference $\dim U_q-\dim V_q$. The conditions below are preserved by further reductions.

\begin{figure}[H]
\centering
\begin{tikzpicture}[every node/.style={font=\small}]
 \node[exvertex,label=below:$a$] (ma) at (0,0) {};
 \node[invertex,label=right:$p$] (mp) at (1.8,1.2) {};
 \node[exvertex,label=above:$c$] (mc) at (3.6,2.4) {};
 \draw[->,excover] (ma)--(mp) node[midway,below right] {$E_{ap}\in U_p$};
 \draw[->,excover] (mp)--(mc) node[midway,below right] {$E_{pc}\in V_p$};
 \draw[->,erelation] (ma) to[bend left=42] node[midway,above left] {$E_{ac}\in Z$} (mc);
 \node[anchor=west,align=left] at (5,.95) {$\dim U_p=1$\\$\dim V_p=1$\\$k_p=1-1=0$};
\end{tikzpicture}
\caption{The matrix units $E_{ap}$, $E_{pc}$, and $E_{ac}$ in the running poset. The arrows represent strict relations of $P_5$, rather than covers. The two solid arrows correspond to $E_{ap}$ and $E_{pc}$, whose bracket is $E_{ac}\in Z$, shown by the dashed arrow. Since $\zeta(E_{ac})\ne0$ generically, the pairing between $U_p$ and $V_p$ is nondegenerate.}
\label{fig:pairedexample}
\end{figure}
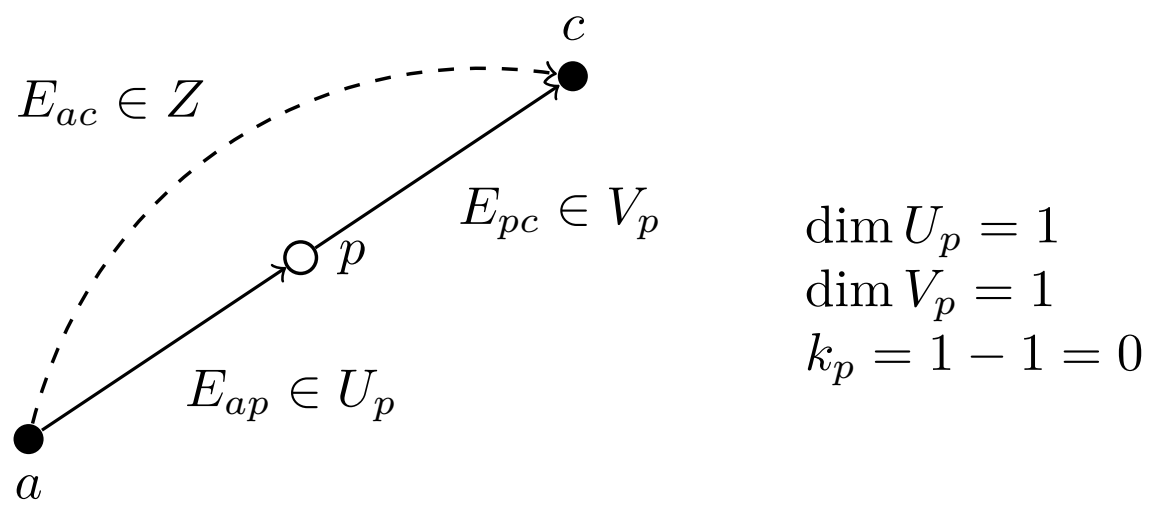

In the paired-module algebra on the interior of the running poset $P_5$, the extremal diagonal matrix units have been omitted. The vertex $p$ has the single extremal predecessor $a$ and the single extremal successor $c$, so $U_p$ and $V_p$ are one-dimensional:
\[
 U_p=\Span\{E_{ap}\},\qquad V_p=\Span\{E_{pc}\},\qquad
 [E_{ap},E_{pc}]=E_{ac}\in Z.
\]
See Figure~\ref{fig:pairedexample}.
The same calculation holds at every internal vertex of $P_5$. Unequal dimensions of $U_q$ and $V_q$ occur in the branching example and in later reductions.

Let $Q$ be a finite poset and consider
\begin{equation}\label{eq:class}
 G=\g(Q)\ltimes\n,
 \qquad \n=Z\oplus L,
 \qquad L=\bigoplus_{q\in Q}(U_q\oplus V_q).
\end{equation}
We require the following conditions.
\begin{enumerate}[label=(\roman*)]
\item $Z$ is central in $G$, and the only possibly nonzero brackets in $\n$ are $[U_q,V_q]\subseteq Z$.
\item The diagonal $\sum t_qE_{qq}$ acts as $-t_q$ on $U_q$ and as $t_q$ on $V_q$. For $x<y$, the root $E_{xy}$ acts as $-\iota_{xy}:U_x\to U_y$ and $\jmath_{xy}:V_y\to V_x$, and annihilates the other vertex summands. These maps are injective, and their unsigned versions compose:
\[
 \iota_{yz}\iota_{xy}=\iota_{xz},\qquad
 \jmath_{xy}\jmath_{yz}=\jmath_{xz}\qquad(x<y<z).
\]
\item This is a representation by derivations of $\n$. In particular, the pairings satisfy
\begin{equation}\label{eq:compatibility}
 [\iota_{xy}u,v]=[u,\jmath_{xy}v]\qquad(u\in U_x,\ v\in V_y).
\end{equation}
\item For generic $\zeta\in Z^*$, each pairing $(u,v)\mapsto\zeta([u,v])$ on $U_q\times V_q$ has rank $\min(\dim U_q,\dim V_q)$.
\end{enumerate}
Zero spaces are allowed. The signed dimension vector
\[
 k_q=\dim U_q-\dim V_q
\]
is order-nondecreasing, since the $U$ dimensions increase and the $V$ dimensions decrease along a relation.

\begin{theorem}\label{thm:paired}
For every algebra \eqref{eq:class} satisfying \textup{(i)--(iv)},
\begin{equation}\label{eq:paired}
 \ind G=\dim Z+J(Q,k).
\end{equation}
For every finite poset $P$, the function in \eqref{eq:Frec} satisfies $F(P)=\ind\g(P)$.
\end{theorem}
We first establish the reductions used in the proof. No bound on the height of $Q$ is imposed.

\subsection{Symplectic elimination and the central cocycle}
After a change of basis, we eliminate the nondegenerate part of each local pairing. Its couplings to the rest of the matrix may change the remaining entries. We retain this correction explicitly.

If $U_q$ has dimension two and $V_q$ has dimension one, the alternating form from a nonzero local pairing has, in a suitable basis, the matrix
\[
 \begin{array}{c@{\qquad}c}
 \begin{pmatrix}0&t&0\\-t&0&0\\0&0&0\end{pmatrix}
 &\begin{gathered}t\ne0:\text{ one nondegenerate pair,}\\
 \text{one radical basis vector.}\end{gathered}
 \end{array}
\]
The unpaired basis vector spans the radical, the subspace of vectors pairing to zero with every vector. Here its dimension is $2-1=1$. We now make this decomposition at every vertex.

Fix generic $\zeta\in Z^*$ and work over its rational-function field. Let
\[
 \omega(v,w)=\zeta([v,w])\quad(v,w\in L),\qquad R=\operatorname{rad}\omega.
\]
At a vertex $q$, the radical $R_q$ has dimension $|k_q|$ and lies in $U_q$ if $k_q>0$, in $V_q$ if $k_q<0$, and is zero if $k_q=0$. Compatibility \eqref{eq:compatibility} shows that $R$ is a $\g(Q)$-module. For example, if $u\in R_x\subseteq U_x$, then
\[
 \zeta([\iota_{xy}u,v])=\zeta([u,\jmath_{xy}v])=0\qquad(v\in V_y),
\]
so $\iota_{xy}u\in R_y$. The induced radical maps are still injective and compose. The argument for $V$ is dual.

Choose, block by block, a split symplectic complement
\begin{equation}\label{eq:split}
 L=R\oplus W,\qquad
 W=\bigoplus_q(\overline U_q\oplus\overline V_q),\qquad
 \overline U_q\subseteq U_q,\quad\overline V_q\subseteq V_q.
\end{equation}
The form $\omega|_W$ is nondegenerate and pairs only $\overline U_q$ with $\overline V_q$ at the same vertex. The complement need not be a $\g(Q)$-submodule.

A coadjoint translation by an element of $L$ makes a functional $f$ vanish on $W$. Indeed, its effect on $f|_L$ is translation by $\omega(v,-)$, and nondegeneracy on $W$ gives the required $v$. It preserves $\zeta$ and $\lambda=f|_R$. Its change to $\mu=f|_{\g(Q)}$ is additive and independent of $\mu$, since iterated brackets of an incidence element with $L$ lie in $L$ and then in $Z$. Thus $\mu$ remains arbitrary.

Put $\mathfrak a=\g(Q)$ and let $\h=\mathfrak a_\lambda=\{a\in\mathfrak a:\lambda(a\cdot r)=0\text{ for every }r\in R\}$ be the stabilizer of $\lambda$. In the order $\mathfrak a,R,W$, the noncentral Kirillov matrix is
\begin{equation}\label{eq:block}
 \begin{pmatrix}
 B_\mu&C_\lambda&M_\lambda\\
 -C_\lambda^{\mathsf t}&0&0\\
 -M_\lambda^{\mathsf t}&0&\Omega
 \end{pmatrix},
\end{equation}
where $C_\lambda(a,r)=\lambda(a\cdot r)$, $M_\lambda(a,w)=\lambda(\operatorname{pr}_R(a\cdot w))$, and $\Omega$ is the matrix of $\omega|_W$. Eliminating the invertible block $\Omega$ replaces $B_\mu$ by $B_\mu+c_\lambda$, where
\begin{equation}\label{eq:cocycle}
 c_\lambda(a,b)=M_\lambda(a,-)\Omega^{-1}M_\lambda(b,-)^{\mathsf t}.
\end{equation}
For $t\ne0$, eliminating the block indexed by the last two rows and columns in the following matrix illustrates the correction in \eqref{eq:cocycle}:
\[
 \begin{pmatrix}
 0&h&\alpha&0\\-h&0&0&\beta\\
 -\alpha&0&0&t\\0&-\beta&-t&0
 \end{pmatrix}
 \quad\text{leaves}\quad
 \begin{pmatrix}0&h-\alpha\beta/t\\-h+\alpha\beta/t&0\end{pmatrix}.
\]
The correction $-\alpha\beta/t$ corresponds to $c_\lambda$; simply deleting the paired rows and columns would give the wrong remaining form.

The rank of $C_\lambda$ is $\dim\mathfrak a-\dim\h$. Pair off that many basis vectors from each of $\mathfrak a$ and $R$. The unpaired subspace of $R$ has dimension $\dim R-\dim\mathfrak a+\dim\h$ and gives zero rows. There is no further correction on $\h$: all outside couplings to the paired block meet only its $\mathfrak a$ half. Consequently,
\begin{equation}\label{eq:exact}
 \ind G=\dim Z+\dim R-D(Q)+\dim\h
       +\gen\corank_{\h}(B_\mu+c_\lambda).
\end{equation}
When $L=R$ is abelian, this is the usual semidirect-product index formula of Ra\"is (1978) \cite{Rais}; the block argument also proves the form needed here.

The restriction of $c_\lambda$ to $\h$ is a scalar Lie $2$-cocycle. Relative to $R\oplus W$, write the representation as
\[
 \rho(a)=\begin{pmatrix}\rho_R(a)&\eta(a)\\0&\overline\rho(a)\end{pmatrix}.
\]
For $a\in\h$ one has $\lambda\rho_R(a)=0$. Hence $\alpha(a)=\lambda\eta(a)$ obeys
\begin{equation}\label{eq:onecocycle}
 \alpha([a,b])=\alpha(a)\overline\rho(b)-\alpha(b)\overline\rho(a).
\end{equation}
The representation $\overline\rho$ preserves the symplectic form on $L/R$. The induced alternating pairing $\langle\ ,\ \rangle$ on its dual therefore satisfies
\[
 \langle\alpha\overline\rho(a),\beta\rangle
 +\langle\alpha,\beta\overline\rho(a)\rangle=0.
\]
Substituting \eqref{eq:onecocycle} in the cyclic sum of $\langle\alpha([a,b]),\alpha(c)\rangle$ makes the six terms cancel in pairs. This is the $2$-cocycle identity for \eqref{eq:cocycle}.

Thus $\h^c=\h\oplus\kk t$ with bracket
\[
 [a,b]_c=[a,b]+c_\lambda(a,b)t
\]
is a Lie algebra. At a nonzero central coordinate $s$, its noncentral Kirillov block is $B_\mu+s c_\lambda=s(B_{\mu/s}+c_\lambda)$. Therefore
\begin{equation}\label{eq:extension}
 \gen\corank_{\h}(B_\mu+c_\lambda)=\ind\h^c-1.
\end{equation}
This argument retains the cocycle; it does not require it to be a coboundary.

\subsection{Normalization of the radical functional}
We normalize $\lambda=f|_R$ to vanish at each retained vertex. Its stabilizer will then consist of $\g(A)$, new incoming and outgoing subspaces, and a central subspace. In Figure~\ref{fig:reduction}, this is the passage from the five internal vertices to the edge $p<q$ and the isolated vertex $y$.

Assume $k\ne0$ and use $X,Y,A$ from \eqref{eq:XY}. Write $a=\sum_q t_qE_{qq}+\sum_{x<y}c_{xy}E_{xy}$ and $\lambda_q=\lambda|_{R_q}$. At a negative vertex $q$, the stabilizer equation, up to a common sign, is
\begin{equation}\label{eq:negative}
 t_q\lambda_q+\sum_{x<q}c_{xq}(\lambda_x\circ\jmath_{xq}|_{R_q})=0.
\end{equation}
Every predecessor is negative, since $k$ is nondecreasing. At a positive vertex the dual equation uses $t_q\lambda_q$ and the covectors $\lambda_y\circ\iota_{qy}|_{R_q}$ for $y>q$. The negative and positive equations involve disjoint root variables.

For a retained negative vertex $q\in A$, at least $-k_q$ vertices of $X$ lie below $q$. Choose $p$ minimal in $\{a\in A:a\leq q\}$. By monotonicity, $k_p\leq k_q<0$. Every predecessor of $p$ is negative and lies outside $A$, hence belongs to $X$. Since $p$ is retained, $d_Q(p)\geq-k_p\geq-k_q$. These predecessors of $p$ also lie below $q$. Each restriction $R_x^*\to R_q^*$ is surjective because the radical map $R_q\to R_x$ is injective. At any fixed $q$, the covectors come from distinct source summands and can be assigned independently. They therefore span $R_q^*$ generically. Choose a nonzero maximal minor for each spanning condition. Their product is nonzero, so the conditions hold simultaneously on a nonempty open set, even when different targets share source coordinates. The positive case is dual, using successors in $Y$.

The roots from $X$ to retained negative vertices commute with one another. For a fixed retained negative vertex $q$, their coadjoint actions translate $\lambda_q$ by the span of the covectors $\lambda_x\circ\jmath_{xq}|_{R_q}$ with $x\in X$ and $x<q$, while fixing the source covectors on $X$. The preceding spanning argument therefore allows $\lambda_q$ to be set to zero. On $R^*$, actions with distinct targets affect different summands, so these normalizations can be made simultaneously. The roots from retained positive vertices to $Y$ do the same on the positive side. These two families also commute, because their endpoints have incompatible signs for composition. We obtain the normalization
\begin{equation}\label{eq:normal}
 \lambda_q=0\qquad(q\in A).
\end{equation}
Use the actual inner actions on $G$ in this step. Their parameters depend on $\zeta$ and $\lambda$, and their effect on $\mu$ is invertible. A further translation by $L$ restores $f|_W=0$ without changing $\lambda$, because $\zeta([L,R])=0$. As before, this translation shifts $\mu$ by a quantity independent of $\mu$. Thus \eqref{eq:normal} and $f|_W=0$ hold together while $\mu$ remains arbitrary.

For $x\in X$, the $d_Q(x)+1$ covectors in \eqref{eq:negative} arise from distinct source summands. For every predecessor $p<x$, injectivity of $R_x\to R_p$ makes the dual restriction $R_p^*\to R_x^*$ surjective, and $\lambda_x$ is independently variable. Since $d_Q(x)+1\leq-k_x=\dim R_x$, these covectors are generically independent. The positive case is dual. These finitely many independence conditions and the preceding spanning conditions hold on a common nonempty open set, again by taking a product of nonzero minors in the original source coordinates. All predecessors of $x$ lie in $X$, so normalization fixes the covectors involved and preserves their independence. It forces $t_x=0$ and kills every root entering $x$. Dually, diagonals in $Y$ and all roots leaving $Y$ vanish in $\h$.

All subsequent kernels and central extensions are taken over the current rational-function field in the fixed generic $\zeta$ and surviving $\lambda$ coordinates; we suppress this scalar extension in the notation.

For $q\in A$, let
\[
 m_q=|\{x\in X:x<q\}|,\qquad n_q=|\{y\in Y:q<y\}|.
\]
The incoming part of $\h$ at $q$ is a subspace $U'_q\subseteq\kk^{m_q}$, namely the kernel of the map in \eqref{eq:negative} when $k_q<0$, and the whole coordinate space otherwise. The outgoing part similarly gives $V'_q\subseteq\kk^{n_q}$. Their dimensions are
\begin{equation}\label{eq:alphabeta}
 \alpha_q=m_q-\max(-k_q,0),\qquad
 \beta_q=n_q-\max(k_q,0),\qquad \alpha_q-\beta_q=k'_q.
\end{equation}
In particular these dimensions are nonnegative. The stabilizer consists exactly of $\g(A)$, these incoming and outgoing spaces, and the central roots $E_{xy}$ with $x\in X$, $y\in Y$, $x<y$. Hence
\begin{equation}\label{eq:hdim}
 \dim\h=D(A)+\sum_{q\in A}(\alpha_q+\beta_q)+e.
\end{equation}

The inherited incidence actions on $U'_q$ and $V'_q$ are zero-extension injections. They preserve the kernels because restriction of the original radical covectors composes along chains. For example, an incoming kernel relation at $q$ remains a relation at $r>q$ after restricting its covectors to $R_r$. If the latter radical equation is absent, there is no constraint to check. The outgoing case is dual. The unsigned injections compose. The only mutual brackets of incoming and outgoing spaces are $[U'_q,V'_q]$, which lie in the $e$-dimensional span of the $X$-to-$Y$ roots. Those roots are central in $\h$ because every possible composable partner would enter $X$ or leave $Y$.

\subsection{Cocycle support and closure at arbitrary height}
We next show that the elimination correction is supported on $U'_q\times V'_q$. This will keep the reduced algebra in the class \eqref{eq:class}, without a height restriction.

At the restored functional, every diagonal has zero $W$-coupling, since it preserves the summands $\overline U_q$ and $\overline V_q$ in \eqref{eq:split}. A root $E_{ab}$ can couple to $W$ only on $\overline U_a$ and $\overline V_b$, with values
\begin{align}
 M_\lambda(E_{ab},u_a)&=-\lambda_b(\operatorname{pr}_{R_b}\iota_{ab}u_a),\notag\\
 M_\lambda(E_{ab},v_b)&=\lambda_a(\operatorname{pr}_{R_a}\jmath_{ab}v_b).
 \label{eq:couplings}
\end{align}
The first value requires a positive radical at $b$ with nonzero $\lambda_b$; by \eqref{eq:normal}, this forces $b\in Y$. The second requires $a\in X$. Since $\Omega^{-1}$ pairs only $\overline U_q$ with $\overline V_q$ at the same vertex, the correction can be nonzero only on composable root pairs
\begin{equation}\label{eq:support}
 E_{xq},\ E_{qy},\qquad x\in X,\quad y\in Y.
\end{equation}
On $\h$, the middle vertex $q$ belongs to $A$: otherwise one of the two root coefficients vanishes on $\h$. Thus $c_\lambda|_\h$ is supported only on $U'_q\times V'_q$. It vanishes whenever either argument belongs to $\g(A)$ or to the designated central $X$-to-$Y$ space. This uses the normalization \eqref{eq:normal} but no restriction on chain length.

It follows that $\h^c$ is another algebra of the class \eqref{eq:class}, now over $A$, with vertex spaces $U'_q,V'_q$ and designated center
\[
 Z'=\Span\{E_{xy}:x\in X,\ y\in Y,\ x<y\}\oplus\kk t,
 \qquad \dim Z'=e+1.
\]
The action of $\g(A)$ is unchanged. The cocycle identity and its support ensure that the new brackets satisfy the derivation condition.

We check the remaining full-rank hypothesis explicitly. For fixed $q\in A$, transitivity supplies every root $E_{xy}$ with $x\in X$ below $q$ and $y\in Y$ above $q$. The free functional coordinates $\mu(E_{xy})$ fill an arbitrary bilinear form on $\kk^{m_q}\times\kk^{n_q}$. Restriction of bilinear forms to $U'_q\times V'_q$ is surjective, so the restricted pairing has generic maximal rank. Adding the fixed cocycle matrix, multiplied by the $t$-coordinate, preserves this assertion, even when that coordinate equals one. Different vertices can share the same $\mu(E_{xy})$ coordinates. For each vertex choose a nonzero maximal minor; the product of these finitely many polynomials is nonzero. All local ranks are consequently maximal simultaneously. The spaces $U'_q,V'_q$ depend on $\zeta$ and $\lambda$, but not on $\mu$; restriction of arbitrary $\mu\in\g(Q)^*$ to $\h$ remains surjective.

\subsection{Extremal diagonal elimination}
We now reduce the original incidence algebra to its internal poset. Relations between extrema account for the outer term in \eqref{eq:Frec}; relations through an internal vertex produce $U_q$ and $V_q$. The extremal panels in Section~\ref{sec:special} display the relations counted in this outer term.

For a nonempty poset $P$, set
\[
 M_q=\{a\in\min(P):a<q\},\qquad
 N_q=\{b\in\max(P):q<b\}\qquad(q\in I).
\]
The subalgebra obtained by omitting the extremal diagonal matrix units is of the class \eqref{eq:class}, with $Q=I$ and
\begin{align*}
 Z&=\Span\{E_{ab}:a,b\in E,\ a<b\},\\
 U_q&=\Span\{E_{aq}:a\in M_q\},\qquad
 V_q=\Span\{E_{qb}:b\in N_q\}.
\end{align*}
Its incidence action and brackets follow from \eqref{eq:units}. The unsigned injections are coordinate extensions, and its signed vector is $\kappa$. At $q$, the local pairing matrix is $(\zeta(E_{ab}))_{a\in M_q,b\in N_q}$. Every entry exists by transitivity and is an independent coordinate in that matrix, so it has generic full rectangular rank. Simultaneous maximal rank follows by the product-of-minors argument.

Let $G_E$ be the graph on $E$ whose edges are $\Rel(E)$. It has $C_P$ components. Indeed, every vertex of $P$ lies between a minimal and a maximal vertex, and a comparability $x<y$ lies on a chain from a minimum below $x$ to a maximum above $y$. These connections show that all extrema of a connected component of $P$ belong to a single component of $G_E$; isolated vertices give the one-vertex cases.

The extremal-diagonal-to-$Z$ block of a generic Kirillov form is the incidence matrix of $G_E$, with each edge column multiplied by its nonzero functional coordinate. Its rank is
\[
 r_E=|E|-C_P.
\]
Replace one extremal diagonal per component by that component's full scalar diagonal, using the internal diagonals as well. The resulting $C_P$ scalar diagonals are central. Pair off the other $r_E$ extremal diagonals against $r_E$ basis vectors of $Z$. The remaining $|\Rel(E)|-r_E$ basis vectors of $Z$ index zero rows and columns. This elimination induces no correction on $\g(I)\oplus L$: $Z$ has zero coupling to that space, so all outside couplings meet only the diagonal side of the paired block.

The remaining matrix on $\g(I)\oplus L$ is therefore exactly the noncentral matrix of the paired-module algebra just described, evaluated at its generic central functional. Thus its index contribution, apart from the $\dim Z$ zero rows contributed by $Z$, is $J(I,\kappa)$ whenever \eqref{eq:paired} is known on $I$. The outer contribution is
\begin{equation}\label{eq:outerconstant}
 C_P+|\Rel(E)|-r_E=|\Rel(E)|-|E|+2C_P.
\end{equation}
This includes disconnected posets and isolated vertices.

\subsection{Completion of the mutual induction}
Extremal elimination reduces an incidence algebra to a paired-module algebra on fewer vertices. A nonzero signed step reduces a paired-module algebra to another on fewer vertices, while the zero-sign case returns to an incidence algebra. We prove the two index statements together.

\begin{proof}[Proof of Theorem~\ref{thm:paired}]
We use induction on vertex number, proving the incidence statement at each size before the paired-module statement at that size. At size zero, $\g(\varnothing)=0$ and an algebra of \eqref{eq:class} is the abelian algebra $Z$, so both statements hold.

Suppose both statements hold at smaller sizes. For $|P|=n>0$, its interior has fewer than $n$ vertices. Extremal elimination and the paired-module induction hypothesis on $I$ give
\[
 \ind\g(P)=|\Rel(E)|-|E|+2C_P+J(I,\kappa)=F(P).
\]
Now let the algebra \eqref{eq:class} have $|Q|=n$. If $k=0$, then $R=0$ and, after normalizing $f|_W=0$, every incidence-to-$W$ coupling vanishes. Symplectic elimination leaves the ordinary incidence Kirillov form and $\dim Z$ zero rows indexed by a basis of $Z$. The incidence statement just proved gives
\[
 \ind G=\dim Z+F(Q)=\dim Z+J(Q,0).
\]
If $k\ne0$, the preceding normalization and support argument identify $\h^c$ as an algebra in the same class on $A$, where $|A|<n$. Its signed vector is $k'=\alpha-\beta$. The induction hypothesis and \eqref{eq:extension} yield
\[
 \ind\h^c=e+1+J(A,k'),\qquad
 \gen\corank_\h(B_\mu+c_\lambda)=e+J(A,k').
\]
Substitute this and \eqref{eq:hdim} into \eqref{eq:exact}. Since $\dim R=\sum_Q|k_q|$, the part in addition to $\dim Z$ is
\begin{equation}\label{eq:dimensionrec}
 \sum_{q\in Q}|k_q|-D(Q)+D(A)
 +\sum_{q\in A}(\alpha_q+\beta_q)+2e+J(A,k').
\end{equation}
One copy of $e$ comes from $\dim\h$, the other from its surviving central corank.

Partition the relations outside $A$ into those within $X$, within $Y$, from $X$ to $A$, from $A$ to $Y$, and from $X$ to $Y$. The middle two classes cancel the corresponding terms in $\sum_A(\alpha+\beta)$. The remaining additive term in \eqref{eq:dimensionrec} is
\[
 \sum_{q\in X\cup Y}(|k_q|-1)-|\Rel(X)|-|\Rel(Y)|+e.
\]
Finally, \eqref{eq:Jrec} follows from the downset and upset identities
\[
 |\Rel(X)|=\sum_{x\in X}d_Q(x),\qquad
 |\Rel(Y)|=\sum_{y\in Y}u_Q(y).\qedhere
\]
\end{proof}

\section{From the recursion to balanced subsets}\label{sec:balancedproof}

We now express the recursive calculation as a count in the original poset. We identify the subsets preserved by the removal rule and replace the recursive terms by the number of connected balanced subsets.

\subsection{A fixed divergence and its largest balanced set}
Although the signed entries change after removal, the combination $k+d-u$ is unchanged. This invariant identifies the surviving balanced set from the original input. The function $\Phi_s$ below records the degree and relation terms whose differences give the contribution of each removal.

For an input $(Q,k)$ of the signed recursion, keep the vector
\begin{equation}\label{eq:s}
 s_q=k_q+d_Q(q)-u_Q(q)
\end{equation}
fixed throughout the signed removals. If $A$ is retained and $k'$ is given by \eqref{eq:kprime}, then
\[
 k'_q+d_A(q)-u_A(q)=s_q\qquad(q\in A).
\]
For a subset $S\subseteq Q$, write
\[
 \Phi_s(S)=\sum_{q\in S}(|s_q|-1)-|\Rel(S)|.
\]
The subscript indicates that $s$ is restricted from the original input rather than recomputed.

For the running input $(I,\kappa)$ from $P_5$, the order $r,p,q,s,t,z$ gives
\[
 k=(0,0,0,0,0,0),\qquad s=(-5,-2,-2,2,2,5),\qquad
 \Phi_s(I)=18-6-13=-1.
\]
The function $\Phi_s$ can be negative; it records part of the calculation, rather than an index by itself. This input already has zero signed vector. In the nonzero signed step of Figure~\ref{fig:reduction}, the order $x,p,y,q,z$ instead gives $s=(-3,-1,0,1,5)$. The retained set $K=\{p,y,q\}$ has restricted vector $(-1,0,1)$, exactly its internal degree difference. This illustrates the invariance of $s$.

\begin{lemma}\label{lem:potential}
For one signed removal $Q\to A$,
\begin{equation}\label{eq:potentialdrop}
 \Phi_s(Q)-\Phi_s(A)
 =\sum_{x\in X}(-k_x-d_Q(x)-1)
  +\sum_{y\in Y}(k_y-u_Q(y)-1)+e.
\end{equation}
\end{lemma}
\begin{proof}
If $x\in X$, then $s_x<-u_Q(x)\leq0$, so $|s_x|=-k_x-d_Q(x)+u_Q(x)$. If $y\in Y$, then $s_y>d_Q(y)\geq0$, so $|s_y|=k_y+d_Q(y)-u_Q(y)$. In the difference of potentials, the extra degree terms are $\sum_Xu_Q+\sum_Yd_Q$. Each relation outside $A$ is counted once in this sum, except an $X$-to-$Y$ relation, which is counted twice. This follows from the downset and upset properties. Subtracting the number of removed relations leaves exactly $e$, proving the identity.
\end{proof}

The preceding lemma gives the additive term for one removal. To determine which vertices remain at termination, we define balance relative to the fixed vector $s$.

Call $S\subseteq Q$ \emph{$s$-balanced} if $d_S(q)-u_S(q)=s_q$ for $q\in S$; the empty set is allowed here. Define
\begin{equation}\label{eq:restrictedk}
 k^S_q=s_q-d_S(q)+u_S(q)
 =k_q+|\{x\in Q\setminus S:x<q\}|-|\{y\in Q\setminus S:q<y\}|.
\end{equation}
This vector is order-nondecreasing on $S$.

\begin{lemma}\label{lem:largest}
For every $S\subseteq Q$,
\begin{equation}\label{eq:bounds}
 S\text{ is }s\text{-balanced}
 \quad\Longleftrightarrow\quad
 -u_S(q)\leq s_q\leq d_S(q)\quad(q\in S).
\end{equation}
The $s$-balanced subsets have a unique largest member $K$. The signed recursion stops at this $K$ with zero signed vector, and
\begin{equation}\label{eq:terminal}
 J(Q,k)=\Phi_s(Q)-\Phi_s(K)+F(K).
\end{equation}
\end{lemma}
\begin{proof}
Balance implies the displayed bounds. Conversely, the bounds say $-d_S\leq k^S\leq u_S$. Thus $k^S\geq0$ at every minimal vertex of $S$ and $k^S\leq0$ at every maximal vertex. Every vertex lies above a minimal vertex and below a maximal vertex, so monotonicity gives $0\leq k^S_q\leq0$ for all $q\in S$. Hence $k^S=0$.

The bounds show closure under unions: at a vertex of a union, use a balanced member containing it; adding vertices only increases its predecessor and successor counts. Hence the union of all $s$-balanced subsets is itself balanced and is the unique largest one, $K$.

No vertex of an $s$-balanced subset can be removed. At a negative removal one has $s_q<-u_{\mathrm{current}}(q)$, contradicting the lower bound from any such subset that has survived so far; the positive case is dual. Thus every balanced subset survives every round. Conversely, the terminal zero signed vector gives $s=d_K-u_K$ on the terminal set. Termination was proved in Section~\ref{sec:recursion}, so the terminal set is exactly the largest balanced member. Summing Lemma~\ref{lem:potential} through the signed rounds and using the terminal value $J(K,0)=F(K)$ proves \eqref{eq:terminal}.
\end{proof}

\subsection{Autonomy and interior containment}
Balance equates the outside predecessor and successor counts at each vertex. Connectivity implies that the predecessor sets themselves, and the successor sets themselves, are constant on the subset. For the balanced edge $\{p,q\}$ in Figure~\ref{fig:examples}, these sets are $\{a,b\}$ and $\{z,c\}$. The following lemma proves this assertion and shows that a connected balanced subset proper in its component contains no extremal vertices.

\begin{figure}[htbp]
\centering
\begin{tikzpicture}[every node/.style={font=\small}]
 \node[exvertex,label=left:$a$] (aa) at (0,0) {};
 \node[invertex,label=left:$r$] (ar) at (0,.75) {};
 \node[invertex,label=left:$p$] (ap) at (-.62,1.5) {};
 \node[invertex,label=right:$q$] (aq) at (.62,1.5) {};
 \node[invertex,label=left:$s$] (as) at (-.62,2.25) {};
 \node[invertex,label=right:$t$] (at) at (.62,2.25) {};
 \node[invertex,label=left:$z$] (az) at (0,3) {};
 \node[exvertex,label=left:$c$] (ac) at (0,3.75) {};
 \foreach \a/\b in {aa/ar,ar/ap,ar/aq,ap/as,ap/at,aq/at,as/az,at/az,az/ac}{\draw[excover] (\a)--(\b);}
 \draw[excover,preaction={draw=white,line width=2.6pt}] (aq)--(as);
 \begin{scope}[on background layer]
  \node[balanced,fit=(ap)(aq)(as)(at),inner xsep=18pt,inner ysep=6pt] {};
  \node[draw=gray,rounded corners=5pt,fit=(aa)(ar),inner xsep=15pt,inner ysep=6pt] {};
  \node[draw=gray,rounded corners=5pt,fit=(az)(ac),inner xsep=15pt,inner ysep=6pt] {};
 \end{scope}
 \node[anchor=west,align=left] at (2.3,.35) {$L=\{a,r\}$\\below every vertex of $S$};
 \node[anchor=west,align=left] at (2.3,1.88) {$S=\{p,q,s,t\}$\\common outside counts $(2,2)$};
 \node[anchor=west,align=left] at (2.3,3.4) {$U=\{z,c\}$\\above every vertex of $S$};
\end{tikzpicture}
\caption{Autonomy in the running poset $P_5$. The red subset $S$ has the same outside predecessor set $L$ and the same outside successor set $U$ at each of its four vertices. Since $|L|=|U|=2$, it is balanced. The diagram shows the full Hasse order; comparisons with every vertex of $S$ are obtained by transitivity.}
\label{fig:autonomy}
\end{figure}
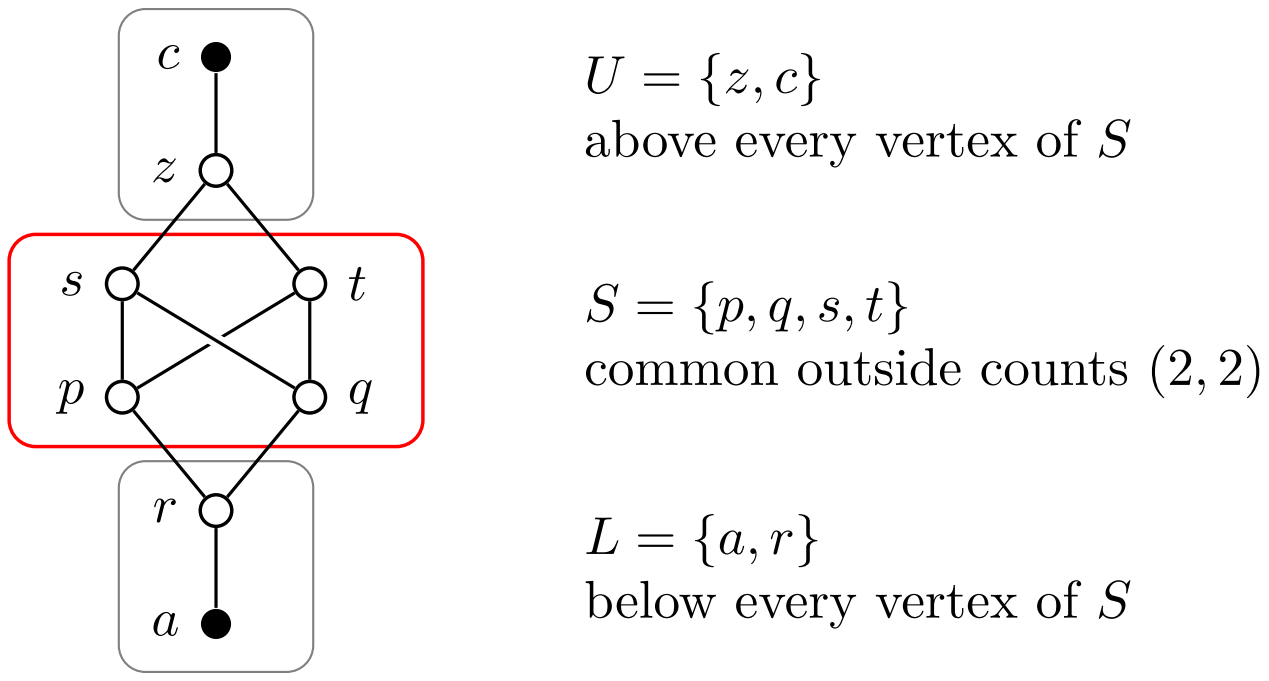

A subset is \emph{autonomous} if every outside vertex is below all of it, above all of it, or incomparable to all of it. Figure~\ref{fig:autonomy} displays these common outside sets for the running family.

\begin{lemma}\label{lem:autonomy}
Every member $S\in\calB(P)$ is autonomous. Its common outside predecessor set and common outside successor set have equal sizes. If $S$ is a proper subset of its connected component in $P$, then $S\subseteq I$.
\end{lemma}
\begin{proof}
For $q\in S$, let $L(q)$ and $U(q)$ be its predecessor and successor sets in $P\setminus S$. Balance gives $|L(q)|=|U(q)|$. If $q<r$ in $S$, then $L(q)\subseteq L(r)$ and $U(r)\subseteq U(q)$, whence
\[
 |L(q)|\leq|L(r)|=|U(r)|\leq|U(q)|=|L(q)|.
\]
All inclusions are equalities. Connectivity propagates equality of the sets along the comparability graph. This proves autonomy and equality of the two common sizes, including the singleton case.

If $S$ is proper in a connected component, some comparability crosses its boundary. At least one common outside set is nonempty, so both are nonempty by balance. Every vertex of $S$ consequently has an outside predecessor and an outside successor, and none is extremal in $P$.
\end{proof}

\subsection{Proof of the index formula}
The numerical recursion and the balanced-subset count both split into component contributions and a remainder on the terminal internal set $K$. We compare these decompositions to prove the formula.

Set
\[
 \Phi(P)=\sum_{q\in P}(|d_P(q)-u_P(q)|-1)-|\Rel(P)|,
 \qquad \Phi(\varnothing)=0.
\]
For the extremal input $(I,\kappa)$ in \eqref{eq:Frec}, its fixed vector satisfies $s_q=d_P(q)-u_P(q)$ for $q\in I$. Let $K\subseteq I$ be the terminal balanced set from Lemma~\ref{lem:largest}. The extremal degree identity is
\begin{equation}\label{eq:extdegree}
 \sum_{q\in E}|d_P(q)-u_P(q)|
 =|\Rel(P)|-|\Rel(I)|+|\Rel(E)|.
\end{equation}
Indeed, an extremal-to-internal relation contributes once to the left side, an extremal-to-extremal relation twice, and an internal relation not at all. Isolated vertices contribute zero. It follows that
\[
 |\Rel(E)|-|E|+\Phi_s(I)=\Phi(P),\qquad \Phi_s(K)=\Phi(K).
\]
Together with \eqref{eq:Frec} and \eqref{eq:terminal}, this gives
\begin{equation}\label{eq:Fphi}
 F(P)-\Phi(P)=2C_P+F(K)-\Phi(K).
\end{equation}

Every connected balanced subset of $P$ is either a whole component of $P$ or, by Lemma~\ref{lem:autonomy}, lies in $I$. In the latter case it is $s$-balanced, so it lies in $K$. Conversely, for $S\subseteq K$, balance in $K$ is equivalent to balance in $P$, because $d_K-u_K=d_P-u_P$ on $K$. Connectivity of $S$ is unchanged. No whole component of $P$ lies in $I$, since every component has an extremum. Consequently,
\begin{equation}\label{eq:Brec}
 B(P)=C_P+B(K).
\end{equation}
For nonempty $P$, the set $K\subseteq I$ has fewer vertices. Induction on $|P|$, beginning with $F(\varnothing)=\Phi(\varnothing)=B(\varnothing)=0$, now combines \eqref{eq:Fphi} and \eqref{eq:Brec} to give
\[
 F(P)=\Phi(P)+2B(P).
\]
Theorem~\ref{thm:paired} identifies $F(P)$ with the full incidence index. This proves \eqref{eq:fullmain}; the splitting \eqref{eq:trace} gives \eqref{eq:main} for nonempty $P$.

\subsection{Laminarity and the size bound}
Figure~\ref{fig:balance} shows nested connected balanced subsets. We prove that any two members of $\calB(P)$ are nested or disjoint, then obtain the size bound by counting the vertices left between successive nested subsets.

It remains to prove the structural statements in Theorem~\ref{thm:main}. Suppose $S,T\in\calB(P)$ overlap but neither contains the other. Put
\[
 A=S\setminus T,\qquad D=S\cap T,\qquad H=T\setminus S.
\]
All three sets are nonempty. For $a\in A$, $d\in D$, and $h\in H$, autonomy of $T$ makes the relation of $a$ to $d$ equal to its relation to $h$. Autonomy of $S$ makes the relation of $a$ to $h$ equal to that of $d$ to $h$. Varying the three vertices shows that either $A<D<H$, or $H<D<A$, or the three blocks are pairwise incomparable. The last case disconnects $S$ and is impossible.

In the first case, every vertex outside $S\cup T$ relates uniformly to that union: its uniform relations to $S$ and $T$ agree on $D$. Let $l$ and $u$ be the sizes of the common lower and upper sets outside the union. Balance of $S$ says $l=u+|H|$, whereas balance of $T$ says $l+|A|=u$. These are incompatible. The reverse orientation is dual. Thus $\calB(P)$ is laminar.

Order this family by inclusion. Its roots are the connected components of $P$. For each member $S$, remove the union of its maximal proper members. By laminarity, the resulting remainders partition $P$. In the chain of Figure~\ref{fig:balance}, the three remainders are $\{1,6\}$, $\{2,5\}$, and $\{3,4\}$; each contains two vertices. The remainder of a singleton member has one vertex. For a nonsingleton connected $S$, a minimal and a maximal vertex of $S$ are distinct, and neither can belong to a proper member contained in $S$: such a member is balanced relative to $S$, so Lemma~\ref{lem:autonomy} applies inside $S$. Its remainder therefore contains at least two vertices. There are $z_P$ singleton members, giving
\[
 |P|\geq z_P+2(B(P)-z_P)=2B(P)-z_P.
\]
This completes the proof of Theorem~\ref{thm:main}.

\section{Specializations and examples}\label{sec:special}

\subsection{Extension of the height two formula}
For nonnegative integers $a,b$, put
\[
 \eta(a,b)=\begin{cases}|a-b|,&a\ne b,\\2,&a=b.\end{cases}
\]
For nonempty $P$, let $b(P)$ count members $S\in\calB(P)$ with $S\subseteq I$ and $|S|\geq2$.

\begin{corollary}\label{cor:corrected}
For every nonempty finite poset $P$, at unrestricted height,
\begin{equation}\label{eq:corrected}
 \ind\g_A(P)=|\Rel(E)|-|P|+2C_P-1+
 \sum_{q\in I}\eta(d_P(q),u_P(q))-|\Rel(I)|+2b(P).
\end{equation}
For height at most two, both correction terms vanish, recovering the formula of Coll and Mayers \textup{(2021)} \cite[Theorems 2 and 9]{CM}.
\end{corollary}
\begin{proof}
Let $z_I=|\{q\in I:d_P(q)=u_P(q)\}|$. Lemma~\ref{lem:autonomy} partitions the family into whole components, balanced internal singletons, and the sets counted by $b(P)$. Hence $B(P)=C_P+z_I+b(P)$. Substitute this in \eqref{eq:main}, use \eqref{eq:extdegree}, and note that $\eta(d,u)=|d-u|+2\mathbf1_{d=u}$. This proves \eqref{eq:corrected}. If the height is at most two, $I$ is an antichain, so $\Rel(I)=\varnothing$ and it has no connected subset of size at least two.
\end{proof}

\subsubsection{Height at most two: the Coll--Mayers formula}
At height at most two, Corollary~\ref{cor:corrected} reduces to the Coll--Mayers formula \cite[Theorems 2 and 9]{CM}
\begin{equation}\label{eq:heighttwo}
 \ind\g_A(P)=|\Rel(E)|-|P|+2C_P-1+
 \sum_{q\in I}\eta(d_P(q),u_P(q)).
\end{equation}
The following examples illustrate both cases of $\eta$.

\begin{example}[The height-two member of the running family]\label{ex:heighttwo}
The induced poset $P_2=\{a\}<\{p,q\}<\{c\}$ has $E=\{a,c\}$, $I=\{p,q\}$, and $C_{P_2}=1$. Its two internal vertices are incomparable. See Figure~\ref{fig:height2running}.
\begin{figure}[H]
\centering
\begin{tikzpicture}[every node/.style={font=\small}]
\begin{scope}[xshift=0.0cm]
\node[font=\small\bfseries] at (0,2.24) {Full poset $P_2$};
\node[exvertex,label=below:$a$] (h20a) at (0,0.0) {};
\node[invertex,label={[xshift=-2mm]left:$p$}] (h20p) at (-0.62,0.78) {};
\node[invertex,label={[xshift=2mm]right:$q$}] (h20q) at (0.62,0.78) {};
\node[exvertex,label=above:$c$] (h20c) at (0,1.56) {};
\draw[excover] (h20a)--(h20p);
\draw[excover] (h20p)--(h20c);
\draw[excover] (h20q)--(h20c);
\draw[excover] (h20a)--(h20q);
\begin{scope}[on background layer]
\draw[red,line width=.65pt] (h20p) circle[radius=6pt];
\draw[red,line width=.65pt] (h20q) circle[radius=6pt];
\end{scope}
\node at (0,-.65) {$|P_2|=4$};
\end{scope}
\begin{scope}[xshift=4.4cm]
\node[font=\small\bfseries] at (0,2.24) {Extremal part $E$};
\node[exvertex,label=below:$a$] (h21a) at (0,0.0) {};
\node[exvertex,label=above:$c$] (h21c) at (0,1.56) {};
\draw[erelation] (h21a)--(h21c);
\node at (0,-.65) {$\Rel(E)=\{(a,c)\}$};
\end{scope}
\begin{scope}[xshift=8.8cm]
\node[font=\small\bfseries] at (0,2.24) {Internal part $I$};
\node[invertex,label={[xshift=-2mm]left:$p$}] (h22p) at (-0.62,0.78) {};
\node[invertex,label={[xshift=2mm]right:$q$}] (h22q) at (0.62,0.78) {};
\begin{scope}[on background layer]
\draw[red,line width=.65pt] (h22p) circle[radius=6pt];
\draw[red,line width=.65pt] (h22q) circle[radius=6pt];
\end{scope}
\node at (0,-.65) {$|\Rel(I)|=0$, $b(P_2)=0$};
\end{scope}
\end{tikzpicture}
\caption{The Coll--Mayers formula on the height-two member of the running family. Filled vertices are extremal and open vertices are internal. Solid edges are covers of the indicated induced poset; the dashed extremal edge is the transitive relation $a<c$. Each outlined singleton is balanced. The internal poset has no strict relations.}
\label{fig:height2running}
\end{figure}
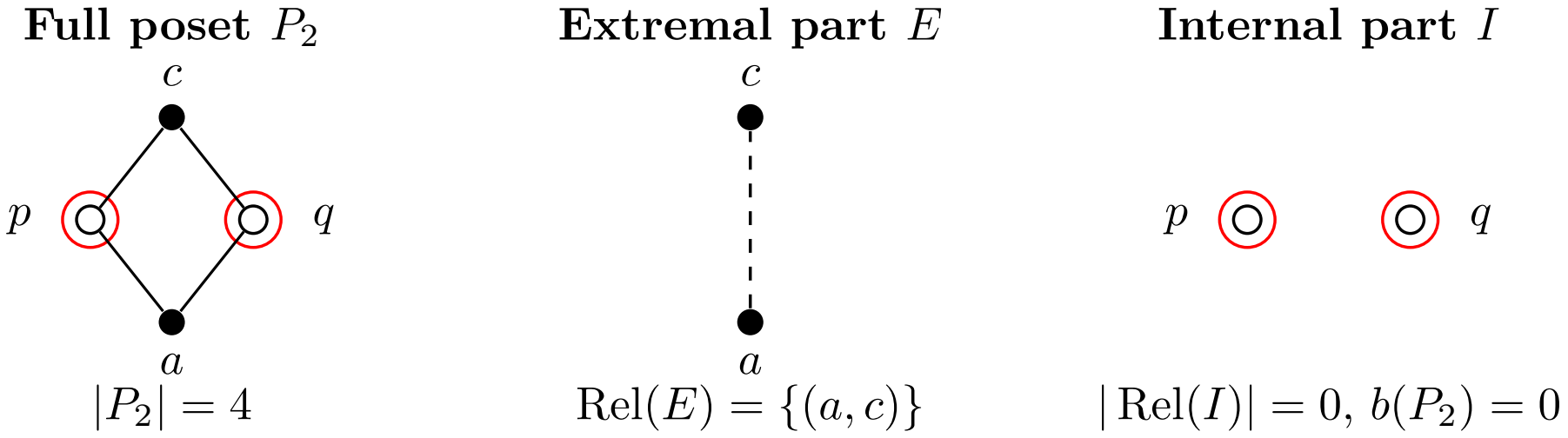
\par\medskip\noindent\textbf{1. List the relations and local counts.}\par\nobreak\smallskip\noindent
The full relation set is
\[
 \Rel(P_2)=\{(a,p),(a,q),(a,c),(p,c),(q,c)\}.
\]
Hence $|\Rel(P_2)|=5$, while
\[
 \Rel(E)=\{(a,c)\},\qquad \Rel(I)=\varnothing.
\]
The four edges of the full Hasse diagram omit the transitive relation $a<c$. The internal data are
\[
\begin{array}{c|rr|rr|r|r}
 v&d_{P_2}(v)&u_{P_2}(v)&d_I(v)&u_I(v)&\kappa_v&\eta(d_{P_2}(v),u_{P_2}(v))\\\hline
 p&1&1&0&0&0&2\\q&1&1&0&0&0&2
\end{array}
\]
\par\medskip\noindent\textbf{2. Identify the balanced subsets.}\par\nobreak\smallskip\noindent
Both singletons have the outside predecessor $a$ and the outside successor $c$. Thus
\[
 \calB(P_2)=\{P_2,\{p\},\{q\}\},\qquad B(P_2)=3,\qquad b(P_2)=0.
\]
The set $\{p,q\}$ is not connected, so it is not counted. Each balanced singleton contributes through $\eta(1,1)=2$.

\par\medskip\noindent\textbf{3. Compute the height-two index.}\par\nobreak\smallskip\noindent
\[
\begin{array}{r r r r r r r|r}
 |\Rel(E)|&-|P_2|&2C_{P_2}&-1&\sum_I\eta&-|\Rel(I)|&2b(P_2)&\ind\g_A(P_2)\\\hline
 1&-4&2&-1&4&0&0&2
\end{array}
\]
The formula of Coll and Mayers gives, directly,
\[
 \ind\g_A(P_2)=1-4+2-1+(2+2)=2.
\]
For comparison, the full degree pairs in the order $a,p,q,c$ are $(0,3),(1,1),(1,1),(3,0)$. Theorem~\ref{thm:main} therefore gives the same value $6-4-5+2\cdot3-1=2$.
\end{example}

\subsection{Height at most three}

\begin{corollary}\label{cor:heightthree}
If $P$ has height at most three, then $b(P)$ is the number of connected components $T$ of $I$ that contain a strict relation and satisfy $\kappa_q=0$ for every $q\in T$.
\end{corollary}
\begin{proof}
Here $I$ has height at most one. A connected subset $S\subseteq I$ of size at least two contains a relation $x<y$. If $S$ is balanced, autonomy implies that any vertex of $I\setminus S$ comparable to $S$ lies below all of $S$ or above all of it. Either alternative extends $x<y$ to a three-vertex chain in $I$, a contradiction. Thus $S$ is a component of $I$. Its outside comparable vertices are all extremal in $P$, so its balance is exactly $\kappa|_S=0$. Conversely, any component with that property is balanced in $P$.
\end{proof}

\begin{example}[The height-three member of the running family]\label{ex:heightthree}
Restore the two vertices $s,t$ to obtain $P_3=\{a\}<\{p,q\}<\{s,t\}<\{c\}$. Now $I=\{p,q,s,t\}$ is connected and contains relations. The extrema remain $E=\{a,c\}$, with $C_{P_3}=1$ and $\Rel(E)=\{(a,c)\}$. See Figure~\ref{fig:height3running}.
\begin{figure}[H]
\centering
\begin{tikzpicture}[every node/.style={font=\small}]
\begin{scope}[xshift=0.0cm]
\node[font=\small\bfseries] at (0,3.02) {Full poset $P_3$};
\node[exvertex,label=below:$a$] (h30a) at (0,0.0) {};
\node[invertex,label=left:$p$] (h30p) at (-0.62,0.78) {};
\node[invertex,label=right:$q$] (h30q) at (0.62,0.78) {};
\node[invertex,label=left:$s$] (h30s) at (-0.62,1.56) {};
\node[invertex,label=right:$t$] (h30t) at (0.62,1.56) {};
\node[exvertex,label=above:$c$] (h30c) at (0,2.34) {};
\draw[excover] (h30p)--(h30s);
\draw[excover] (h30a)--(h30p);
\draw[excover] (h30q)--(h30t);
\draw[excover] (h30t)--(h30c);
\draw[excover] (h30s)--(h30c);
\draw[excover] (h30a)--(h30q);
\draw[excover] (h30p)--(h30t);
\draw[excover,preaction={draw=white,line width=2.6pt}] (h30q)--(h30s);
\begin{scope}[on background layer]
\node[balanced,fit=(h30p)(h30q)(h30s)(h30t),inner xsep=18pt,inner ysep=8pt] {};
\end{scope}
\node at (0,-.65) {$|P_3|=6$};
\end{scope}
\begin{scope}[xshift=4.4cm]
\node[font=\small\bfseries] at (0,3.02) {Extremal part $E$};
\node[exvertex,label=below:$a$] (h31a) at (0,0.0) {};
\node[exvertex,label=above:$c$] (h31c) at (0,2.34) {};
\draw[erelation] (h31a)--(h31c);
\node at (0,-.65) {$\Rel(E)=\{(a,c)\}$};
\end{scope}
\begin{scope}[xshift=8.8cm]
\node[font=\small\bfseries] at (0,3.02) {Internal part $I$};
\node[invertex,label=left:$p$] (h32p) at (-0.62,0.78) {};
\node[invertex,label=right:$q$] (h32q) at (0.62,0.78) {};
\node[invertex,label=left:$s$] (h32s) at (-0.62,1.56) {};
\node[invertex,label=right:$t$] (h32t) at (0.62,1.56) {};
\draw[excover] (h32p)--(h32s);
\draw[excover] (h32q)--(h32t);
\draw[excover] (h32p)--(h32t);
\draw[excover,preaction={draw=white,line width=2.6pt}] (h32q)--(h32s);
\begin{scope}[on background layer]
\node[balanced,fit=(h32p)(h32q)(h32s)(h32t),inner xsep=18pt,inner ysep=8pt] {};
\end{scope}
\node at (0,-.65) {$|\Rel(I)|=4$, $b(P_3)=1$};
\end{scope}
\end{tikzpicture}
\caption{The height-three member of the same family. The internal component has four strict relations, all four of which are covers. It is balanced as a whole because its only outside predecessor is $a$ and its only outside successor is $c$. Its individual vertices are not balanced singletons. Crossings without a vertex are not additional elements.}
\label{fig:height3running}
\end{figure}
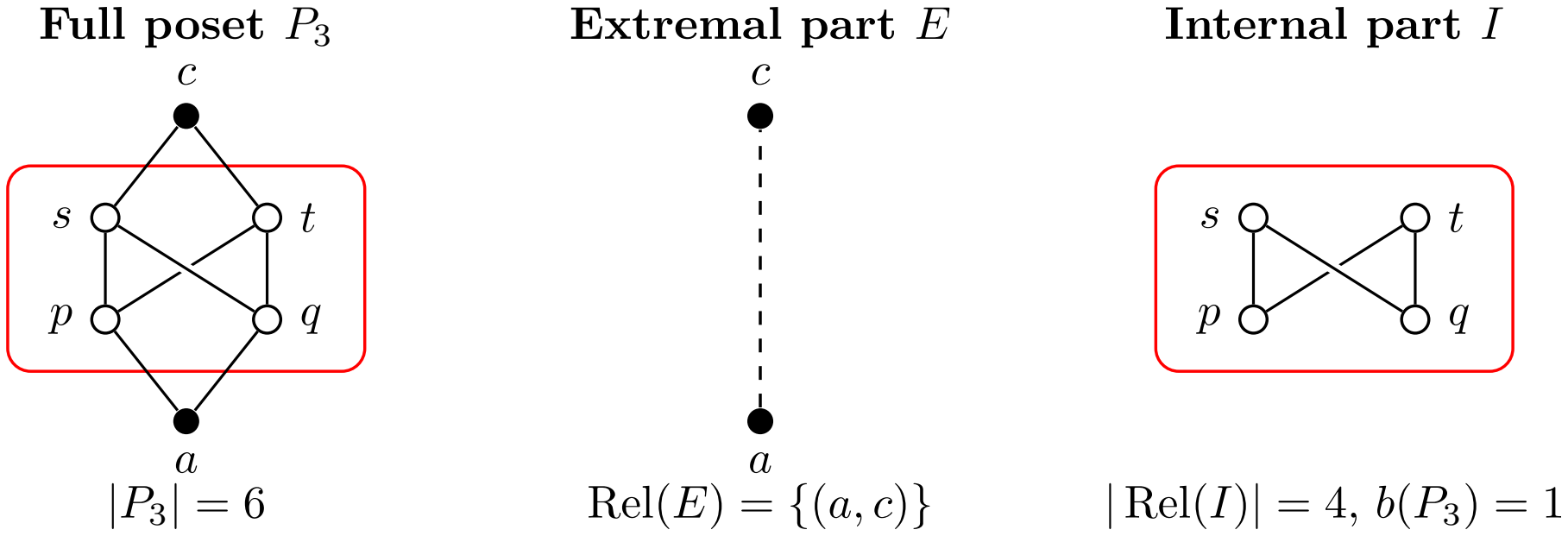
\par\medskip\noindent\textbf{1. List the internal relations and degree counts.}\par\nobreak\smallskip\noindent
\[
 \Rel(I)=\{(p,s),(p,t),(q,s),(q,t)\},\qquad |\Rel(I)|=4.
\]
There are also four relations from $a$ into $I$, four from $I$ to $c$, and $(a,c)$. Thus $|\Rel(P_3)|=4+4+4+1=13$. All internal data are
\[
\begin{array}{c|rr|rr|r|r}
 v&d_{P_3}(v)&u_{P_3}(v)&d_I(v)&u_I(v)&\kappa_v&\eta(d_{P_3}(v),u_{P_3}(v))\\\hline
 p&1&3&0&2&0&2\\q&1&3&0&2&0&2\\s&3&1&2&0&0&2\\t&3&1&2&0&0&2
\end{array}
\]
Here $\eta=2$ is obtained from $|1-3|$ or $|3-1|$, rather than from equality of the two counts.

\par\medskip\noindent\textbf{2. Count the balanced internal component.}\par\nobreak\smallskip\noindent
For every vertex of $I$, the outside predecessor set is $\{a\}$ and the outside successor set is $\{c\}$. Also $\kappa=0$ on $I$. Corollary~\ref{cor:heightthree} therefore gives
\[
 \calB(P_3)=\{P_3,I\},\qquad B(P_3)=2,\qquad b(P_3)=1.
\]
No internal singleton is balanced, and there is only one internal component.

\par\medskip\noindent\textbf{3. Compute the index and the correction.}\par\nobreak\smallskip\noindent
\[
\begin{array}{r r r r r r r|r}
 |\Rel(E)|&-|P_3|&2C_{P_3}&-1&\sum_I\eta&-|\Rel(I)|&2b(P_3)&\ind\g_A(P_3)\\\hline
 1&-6&2&-1&8&-4&2&2
\end{array}
\]
The height-two expression contributes $4$, and the internal correction is $-4+2=-2$. Hence
\[
 \ind\g_A(P_3)=1-6+2-1+(2+2+2+2)-4+2\cdot1=2.
\]
The full degree pairs, in the order $a,p,q,s,t,c$, are $(0,5),(1,3),(1,3),(3,1),(3,1),(5,0)$. Their absolute differences sum to $18$. Substituting these counts into Theorem~\ref{thm:main} gives the same value, $18-6-13+2\cdot2-1=2$.
\end{example}

\subsection{Height at most four}

\begin{corollary}\label{cor:heightfour}
If $P$ has height at most four, the nontrivial internal subsets counted by $b(P)$ are pairwise disjoint.
\end{corollary}
\begin{proof}
By laminarity, overlap would imply strict containment $S\subsetneq T$. Both are balanced in $P$, so $S$ is balanced in $T$. Lemma~\ref{lem:autonomy} gives a vertex of $T$ below every element of $S$ and one above every element of $S$. Since $S$ contains a relation, this makes a four-vertex chain in $T\subseteq I$, contradicting height$(I)\leq2$.
\end{proof}
At larger height the sets counted by $b(P)$ may nest. Replacing their total number by a maximum disjoint subfamily would therefore change the formula.

\begin{example}[The height-four member of the running family]\label{ex:heightfourrunning}
Restore $z$ to obtain $P_4=\{a\}<\{p,q\}<\{s,t\}<\{z\}<\{c\}$. Its internal set is $I=\{p,q,s,t,z\}$, while $E=\{a,c\}$, $C_{P_4}=1$, and $\Rel(E)=\{(a,c)\}$. See Figure~\ref{fig:height4running}.
\begin{figure}[H]
\centering
\begin{tikzpicture}[every node/.style={font=\small}]
\begin{scope}[xshift=0.0cm]
\node[font=\small\bfseries] at (0,3.8000000000000003) {Full poset $P_4$};
\node[exvertex,label=below:$a$] (h40a) at (0,0.0) {};
\node[invertex,label=left:$p$] (h40p) at (-0.62,0.78) {};
\node[invertex,label=right:$q$] (h40q) at (0.62,0.78) {};
\node[invertex,label=left:$s$] (h40s) at (-0.62,1.56) {};
\node[invertex,label=right:$t$] (h40t) at (0.62,1.56) {};
\node[invertex,label=left:$z$] (h40z) at (0,2.34) {};
\node[exvertex,label=above:$c$] (h40c) at (0,3.12) {};
\draw[excover] (h40p)--(h40s);
\draw[excover] (h40a)--(h40p);
\draw[excover] (h40z)--(h40c);
\draw[excover] (h40q)--(h40t);
\draw[excover] (h40t)--(h40z);
\draw[excover] (h40a)--(h40q);
\draw[excover] (h40s)--(h40z);
\draw[excover] (h40p)--(h40t);
\draw[excover,preaction={draw=white,line width=2.6pt}] (h40q)--(h40s);
\begin{scope}[on background layer]
\node[balanced,fit=(h40p)(h40q)(h40s)(h40t)(h40z),inner xsep=18pt,inner ysep=8pt] {};
\end{scope}
\node at (0,-.65) {$|P_4|=7$};
\end{scope}
\begin{scope}[xshift=4.4cm]
\node[font=\small\bfseries] at (0,3.8000000000000003) {Extremal part $E$};
\node[exvertex,label=below:$a$] (h41a) at (0,0.0) {};
\node[exvertex,label=above:$c$] (h41c) at (0,3.12) {};
\draw[erelation] (h41a)--(h41c);
\node at (0,-.65) {$\Rel(E)=\{(a,c)\}$};
\end{scope}
\begin{scope}[xshift=8.8cm]
\node[font=\small\bfseries] at (0,3.8000000000000003) {Internal part $I$};
\node[invertex,label=left:$p$] (h42p) at (-0.62,0.78) {};
\node[invertex,label=right:$q$] (h42q) at (0.62,0.78) {};
\node[invertex,label=left:$s$] (h42s) at (-0.62,1.56) {};
\node[invertex,label=right:$t$] (h42t) at (0.62,1.56) {};
\node[invertex,label=left:$z$] (h42z) at (0,2.34) {};
\draw[excover] (h42p)--(h42s);
\draw[excover] (h42q)--(h42t);
\draw[excover] (h42t)--(h42z);
\draw[excover] (h42s)--(h42z);
\draw[excover] (h42p)--(h42t);
\draw[excover,preaction={draw=white,line width=2.6pt}] (h42q)--(h42s);
\begin{scope}[on background layer]
\node[balanced,fit=(h42p)(h42q)(h42s)(h42t)(h42z),inner xsep=18pt,inner ysep=8pt] {};
\end{scope}
\node at (0,-.65) {$|\Rel(I)|=8$, $b(P_4)=1$};
\end{scope}
\end{tikzpicture}
\caption{The height-four member of the running family. The internal Hasse diagram has six edges, while the internal order has eight strict relations: $p<z$ and $q<z$ follow by transitivity. The single red outline is the one nontrivial internal balanced subset. Filled vertices are extrema and open vertices are internal.}
\label{fig:height4running}
\end{figure}
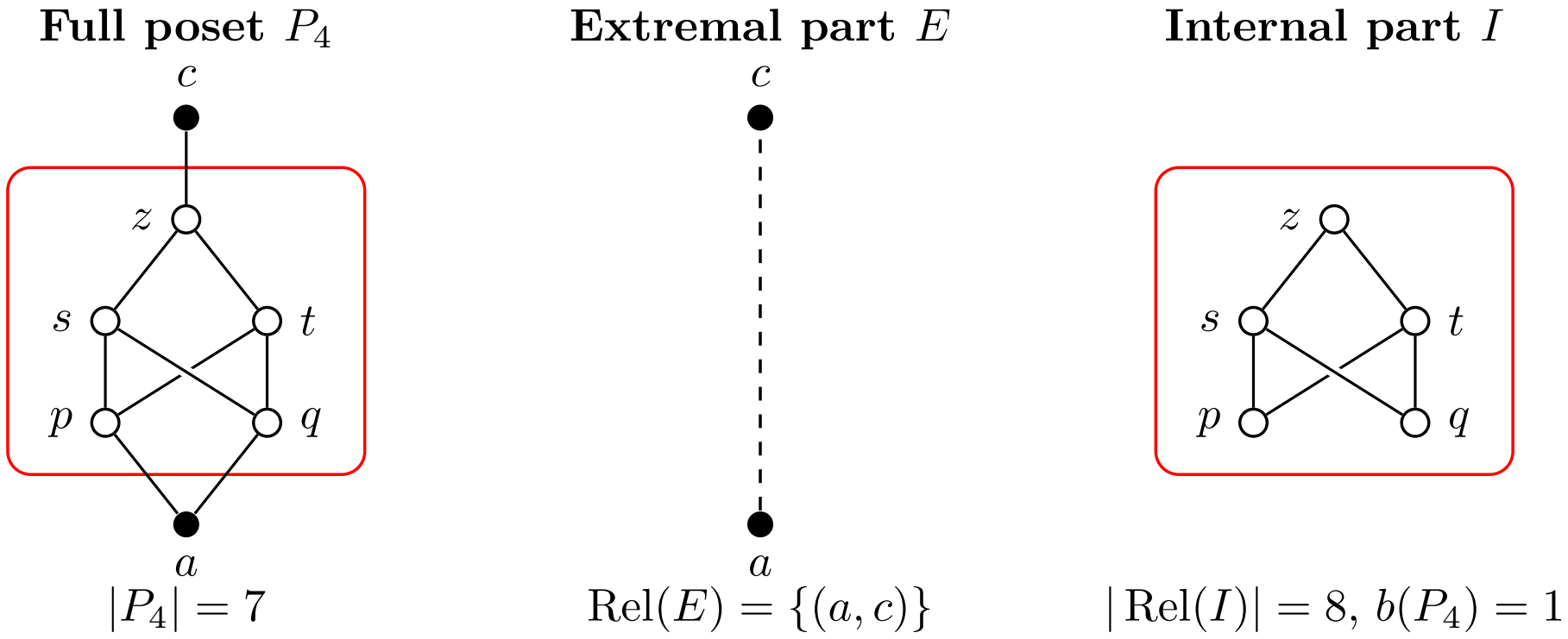
\par\medskip\noindent\textbf{1. Count the internal relations and vertex terms.}\par\nobreak\smallskip\noindent
\[
 \Rel(I)=\{(p,s),(p,t),(q,s),(q,t),(s,z),(t,z),(p,z),(q,z)\}.
\]
Together with five relations from $a$ into $I$, five from $I$ to $c$, and $(a,c)$, these give $|\Rel(P_4)|=8+5+5+1=19$. The complete internal table is
\[
\begin{array}{c|rr|rr|r|r}
 v&d_{P_4}(v)&u_{P_4}(v)&d_I(v)&u_I(v)&\kappa_v&\eta(d_{P_4}(v),u_{P_4}(v))\\\hline
 p&1&4&0&3&0&3\\q&1&4&0&3&0&3\\s&3&2&2&1&0&1\\t&3&2&2&1&0&1\\z&5&1&4&0&0&4
\end{array}
\]
Thus $\sum_I\eta=3+3+1+1+4=12$.

\par\medskip\noindent\textbf{2. Identify the balanced subsets.}\par\nobreak\smallskip\noindent
The whole internal set is balanced, with outside sets $\{a\}$ and $\{c\}$. It is the only proper connected balanced subset:
\[
 \calB(P_4)=\{P_4,I\},\qquad B(P_4)=2,\qquad b(P_4)=1.
\]
Any proper connected balanced subset inside $I$ must avoid its extrema $p,q,z$ by Lemma~\ref{lem:autonomy}. It would therefore lie in $\{s,t\}$. That set is disconnected, and neither singleton is balanced because $d_{P_4}=3\ne2=u_{P_4}$ there. No further subset qualifies.

\par\medskip\noindent\textbf{3. Compute the index.}\par\nobreak\smallskip\noindent
\[
\begin{array}{r r r r r r r|r}
 |\Rel(E)|&-|P_4|&2C_{P_4}&-1&\sum_I\eta&-|\Rel(I)|&2b(P_4)&\ind\g_A(P_4)\\\hline
 1&-7&2&-1&12&-8&2&1
\end{array}
\]
The height-two expression contributes $7$, and the internal correction is $-8+2=-6$. Thus
\[
 \ind\g_A(P_4)=1-7+2-1+12-8+2\cdot1=1.
\]
The extrema have degree pairs $(0,6)$ and $(6,0)$; together with the table, the absolute degree differences sum to $24$. Theorem~\ref{thm:main} gives $24-7-19+2\cdot2-1=1$.
\end{example}

The running family has a balanced internal set equal to all of $I$. At height four, a qualifying set can also be a proper part of a connected $I$. The following separate example is the one used for the nonzero signed removal in Figure~\ref{fig:reduction}.

\begin{example}[A branching poset of height four]\label{ex:nine}
Let $P$ have vertices $a,b,x,p,y,q,z,c,d$ and cover relations
\[
 a<x,\quad a<p,\quad b<p,\quad x<y,\quad p<q,\quad
 y<z,\quad q<z,\quad z<c,\quad x<d.
\]
The longest chains, such as $a<x<y<z<c$, have four strict steps. Figure~\ref{fig:examples} separates the extremal and internal parts while marking the two proper connected balanced subsets.

\begin{figure}[H]
\centering
\begin{tikzpicture}[every node/.style={font=\small}]
\begin{scope}
 \node[font=\small\bfseries] at (-.2,4.65) {Full poset $P$};
 \node[exvertex,label=below:$a$] (a) at (-.9,0) {};
 \node[exvertex,label=below:$b$] (b) at (1.2,0) {};
 \node[invertex,label=left:$x$] (x) at (-1.2,1) {};
 \node[invertex,label={[xshift=2mm]right:$p$}] (p) at (1.2,1) {};
 \node[invertex,label={[xshift=-2mm]left:$y$}] (y) at (-.6,2) {};
 \node[invertex,label={[xshift=2mm]right:$q$}] (q) at (1.2,2) {};
 \node[invertex,label=left:$z$] (z) at (.3,3) {};
 \node[exvertex,label=above:$c$] (c) at (.3,4) {};
 \node[exvertex,label=above:$d$] (d) at (-2,3) {};
 \foreach \aa/\bb in {a/x,a/p,b/p,x/y,p/q,y/z,q/z,z/c,x/d}{\draw[excover] (\aa)--(\bb);}
 \begin{scope}[on background layer]
  \node[balanced,fit=(p)(q),inner xsep=7pt,inner ysep=6pt] {};
  \node[balanced,circle,fit=(y),inner sep=5pt] {};
 \end{scope}
 \node at (-.2,-.7) {$C_P=1$,\quad $|P|=9$};
\end{scope}
\begin{scope}[xshift=5cm]
 \node[font=\small\bfseries] at (0,4.65) {Extremal part $E$};
 \node[exvertex,label=below:$a$] (ha) at (-.8,.8) {};
 \node[exvertex,label=below:$b$] (hb) at (.8,.8) {};
 \node[exvertex,label=above:$d$] (hd) at (-.8,3.2) {};
 \node[exvertex,label=above:$c$] (hc) at (.8,3.2) {};
 \foreach \aa/\bb in {ha/hd,ha/hc,hb/hc}{\draw[erelation] (\aa)--(\bb);}
 \node at (0,-.7) {$|\Rel(E)|=3$};
\end{scope}
\begin{scope}[xshift=9.9cm]
 \node[font=\small\bfseries] at (.2,4.65) {Internal part $I$};
 \node[invertex,label=left:$x$] (ix) at (-.7,.8) {};
 \node[invertex,label={[xshift=2mm]right:$p$}] (ip) at (1.1,.8) {};
 \node[invertex,label={[xshift=-2mm]left:$y$}] (iy) at (-.7,2) {};
 \node[invertex,label={[xshift=2mm]right:$q$}] (iq) at (1.1,2) {};
 \node[invertex,label=above:$z$] (iz) at (.2,3.2) {};
 \foreach \aa/\bb in {ix/iy,iy/iz,ip/iq,iq/iz}{\draw[excover] (\aa)--(\bb);}
 \begin{scope}[on background layer]
  \node[balanced,fit=(ip)(iq),inner xsep=7pt,inner ysep=6pt] {};
  \node[balanced,circle,fit=(iy),inner sep=5pt] {};
 \end{scope}
 \node at (.2,-.7) {$|\Rel(I)|=6$,\quad $b(P)=1$};
\end{scope}
\end{tikzpicture}
\caption{A full Hasse diagram and its extremal/internal dissection. Filled vertices are extremal and open vertices are internal. Solid lines show covers of the indicated induced poset. All three dashed extremal relations are transitive relations in $P$. The internal Hasse diagram has four edges, but $\Rel(I)$ has six members: the additional relations are $x<z$ and $p<z$. Red outlines mark $\{y\}$ and $\{p,q\}$; only the latter is counted by $b(P)$.}
\label{fig:examples}
\end{figure}
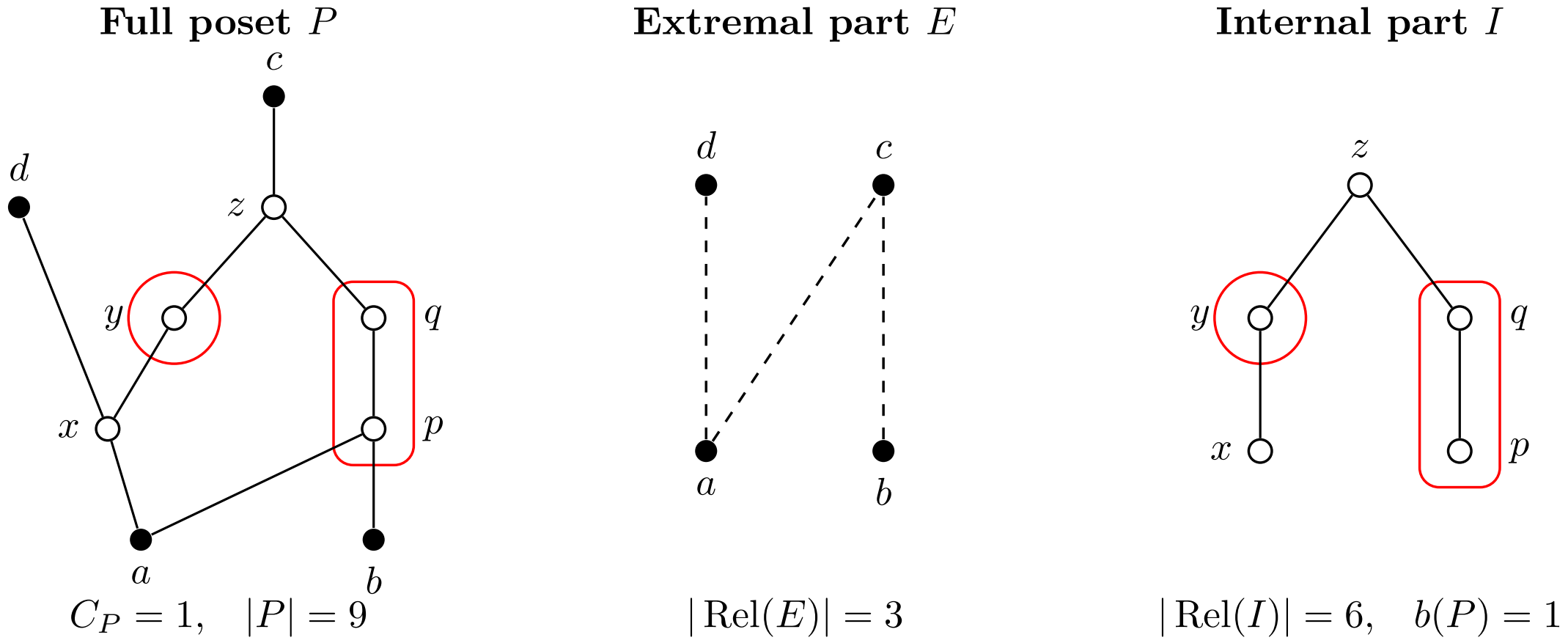

\par\medskip\noindent\textbf{1. List the extremal and internal relations.}\par\nobreak\smallskip\noindent
Here
\[
 E=\{a,b,c,d\},\qquad I=\{x,p,y,q,z\},\qquad C_P=1.
\]
The complete strict relation lists for these induced parts are
\[
\begin{aligned}
 \Rel(E)&=\{(a,c),(a,d),(b,c)\},\\
 \Rel(I)&=\{(x,y),(x,z),(y,z),(p,q),(p,z),(q,z)\}.
\end{aligned}
\]
In particular, $|\Rel(E)|=3$ and $|\Rel(I)|=6$; neither number is obtained by counting only the covers of $P$ having endpoints in that part. The strict relations of $P$ are given by the following successor lists:
\[
\begin{array}{c|l}
 v&\{w\in P:v<w\}\\\hline
 a&\{x,p,y,q,z,c,d\}\\
 b&\{p,q,z,c\}\\
 x&\{y,z,c,d\}\\
 p&\{q,z,c\}\\
 y&\{z,c\}\\
 q&\{z,c\}\\
 z&\{c\}\\
 c,d&\varnothing
\end{array}
\]
The row sizes give $|\Rel(P)|=7+4+4+3+2+2+1=23$.

\par\medskip\noindent\textbf{2. Compute the vertex counts.}\par\nobreak\smallskip\noindent
The strict degree counts in the full poset are
\[
\begin{array}{c|rrrrrrrrr}
 v&a&b&x&p&y&q&z&c&d\\\hline
 d_P(v)&0&0&1&2&2&3&6&7&2\\
 u_P(v)&7&4&4&3&2&2&1&0&0
\end{array}
\]
For each internal vertex, all terms needed in the specialization are
\[
\begin{array}{c|rr|rr|r|r}
 v&d_P(v)&u_P(v)&d_I(v)&u_I(v)&\kappa_v&\eta(d_P(v),u_P(v))\\\hline
 x&1&4&0&2&-1&3\\
 p&2&3&0&2&1&1\\
 y&2&2&1&1&0&2\\
 q&3&2&1&1&1&1\\
 z&6&1&4&0&1&5
\end{array}
\]
Thus $\sum_{v\in I}\eta(d_P(v),u_P(v))=3+1+2+1+5=12$.

\par\medskip\noindent\textbf{3. Identify the balanced subsets.}\par\nobreak\smallskip\noindent
The connected balanced subsets are exactly $P$, $\{y\}$, and $\{p,q\}$. The proper subsets can be checked vertex by vertex using the complete outside sets:
\[
\begin{array}{c|c|c|c|c}
 S&v\in S&\{w\notin S:w<v\}&\{w\notin S:v<w\}&\text{outside counts}\\\hline
 \{y\}&y&\{a,x\}&\{z,c\}&(2,2)\\
 \{p,q\}&p&\{a,b\}&\{z,c\}&(2,2)\\
 \{p,q\}&q&\{a,b\}&\{z,c\}&(2,2)
\end{array}
\]
The singleton $\{y\}$ contributes through $\eta(2,2)=2$. The edge $\{p,q\}$ contributes through $2b(P)=2$, so $b(P)=1$ and $B(P)=3$. These two proper balanced subsets are disjoint. The set counted by $b(P)$ is a proper subset of the connected internal poset $I$; $I$ itself is not balanced.

To verify that the list is exhaustive, use the signed reduction in Figure~\ref{fig:reduction}. The signed vector is $(-1,1,0,1,1)$ in the order $x,p,y,q,z$. Its first signed removal has $X=\{x\}$ and $Y=\{z\}$, leaving $K=\{p,y,q\}$ with zero signed vector and the single relation $p<q$. The connected balanced subsets of $K$ are exactly $\{p,q\}$ and $\{y\}$, confirming the list above.

\par\medskip\noindent\textbf{4. Compute the index.}\par\nobreak\smallskip\noindent
\[
\begin{array}{r r r r r r r|r}
 |\Rel(E)|&-|P|&2C_P&-1&\sum_I\eta&-|\Rel(I)|&2b(P)&\ind\g_A(P)\\\hline
 3&-9&2&-1&12&-6&2&3
\end{array}
\]
The height-two expression contributes $7$, and the internal correction is $-6+2=-4$. The unrestricted-height specialization therefore gives
\[
 \ind\g_A(P)=3-9+2-1+12-6+2\cdot1=3.
\]
The full formula gives the same result: $\sum_{v\in P}|d_P(v)-u_P(v)|=30$, and hence
\[
 \ind\g_A(P)=30-9-23+2\cdot3-1=3.
\]
The correction would be lost if balanced internal subsets were required to be whole components of $I$: here $I$ is connected and its signed vector is not zero.
\end{example}

\subsection{Height five and the first nested internal subsets}
Corollary~\ref{cor:heightfour} gives disjoint nontrivial internal balanced subsets at height at most four. In $P_5$, two such subsets are nested. Both must be counted in \eqref{eq:corrected}.

\begin{example}[The height-five member of the running family]\label{ex:heightfive}
Restore $r$, so that $P_5=\{a\}<\{r\}<\{p,q\}<\{s,t\}<\{z\}<\{c\}$. Here $E=\{a,c\}$, $I=\{r,p,q,s,t,z\}$, $C_{P_5}=1$, and $\Rel(E)=\{(a,c)\}$. See Figure~\ref{fig:height5running}.
\begin{figure}[H]
\centering
\begin{tikzpicture}[every node/.style={font=\small}]
\begin{scope}[xshift=0.0cm]
\node[font=\small\bfseries] at (0,4.58) {Full poset $P_5$};
\node[exvertex,label=below:$a$] (h50a) at (0,0.0) {};
\node[invertex,label=left:$r$] (h50r) at (0,0.78) {};
\node[invertex,label=left:$p$] (h50p) at (-0.62,1.56) {};
\node[invertex,label=right:$q$] (h50q) at (0.62,1.56) {};
\node[invertex,label=left:$s$] (h50s) at (-0.62,2.34) {};
\node[invertex,label=right:$t$] (h50t) at (0.62,2.34) {};
\node[invertex,label=left:$z$] (h50z) at (0,3.12) {};
\node[exvertex,label=above:$c$] (h50c) at (0,3.9000000000000004) {};
\draw[excover] (h50a)--(h50r);
\draw[excover] (h50r)--(h50p);
\draw[excover] (h50r)--(h50q);
\draw[excover] (h50p)--(h50s);
\draw[excover] (h50p)--(h50t);
\draw[excover] (h50q)--(h50t);
\draw[excover] (h50s)--(h50z);
\draw[excover] (h50t)--(h50z);
\draw[excover] (h50z)--(h50c);
\draw[excover,preaction={draw=white,line width=2.6pt}] (h50q)--(h50s);
\begin{scope}[on background layer]
\node[balanced,fit=(h50r)(h50p)(h50q)(h50s)(h50t)(h50z),inner xsep=18pt,inner ysep=8pt] {};
\node[balanced,dashed,fit=(h50p)(h50q)(h50s)(h50t),inner xsep=12pt,inner ysep=5pt] {};
\end{scope}
\node at (0,-.65) {$|P_5|=8$};
\end{scope}
\begin{scope}[xshift=4.4cm]
\node[font=\small\bfseries] at (0,4.58) {Extremal part $E$};
\node[exvertex,label=below:$a$] (h51a) at (0,0.0) {};
\node[exvertex,label=above:$c$] (h51c) at (0,3.9000000000000004) {};
\draw[erelation] (h51a)--(h51c);
\node at (0,-.65) {$\Rel(E)=\{(a,c)\}$};
\end{scope}
\begin{scope}[xshift=8.8cm]
\node[font=\small\bfseries] at (0,4.58) {Internal part $I$};
\node[invertex,label=left:$r$] (h52r) at (0,0.78) {};
\node[invertex,label=left:$p$] (h52p) at (-0.62,1.56) {};
\node[invertex,label=right:$q$] (h52q) at (0.62,1.56) {};
\node[invertex,label=left:$s$] (h52s) at (-0.62,2.34) {};
\node[invertex,label=right:$t$] (h52t) at (0.62,2.34) {};
\node[invertex,label=left:$z$] (h52z) at (0,3.12) {};
\draw[excover] (h52r)--(h52p);
\draw[excover] (h52r)--(h52q);
\draw[excover] (h52p)--(h52s);
\draw[excover] (h52p)--(h52t);
\draw[excover] (h52q)--(h52t);
\draw[excover] (h52s)--(h52z);
\draw[excover] (h52t)--(h52z);
\draw[excover,preaction={draw=white,line width=2.6pt}] (h52q)--(h52s);
\begin{scope}[on background layer]
\node[balanced,fit=(h52r)(h52p)(h52q)(h52s)(h52t)(h52z),inner xsep=18pt,inner ysep=8pt] {};
\node[balanced,dashed,fit=(h52p)(h52q)(h52s)(h52t),inner xsep=12pt,inner ysep=5pt] {};
\end{scope}
\node at (0,-.65) {$|\Rel(I)|=13$, $b(P_5)=2$};
\end{scope}
\end{tikzpicture}
\caption{The height-five parent of the preceding induced posets. The larger red outline is $I=\{r,p,q,s,t,z\}$; the smaller dashed red outline is $S=\{p,q,s,t\}$. Both are connected and balanced. Thus the family is laminar (disjoint or nested), but its members need not be pairwise disjoint. The internal Hasse diagram has eight covers, whereas the internal order has thirteen strict relations.}
\label{fig:height5running}
\end{figure}
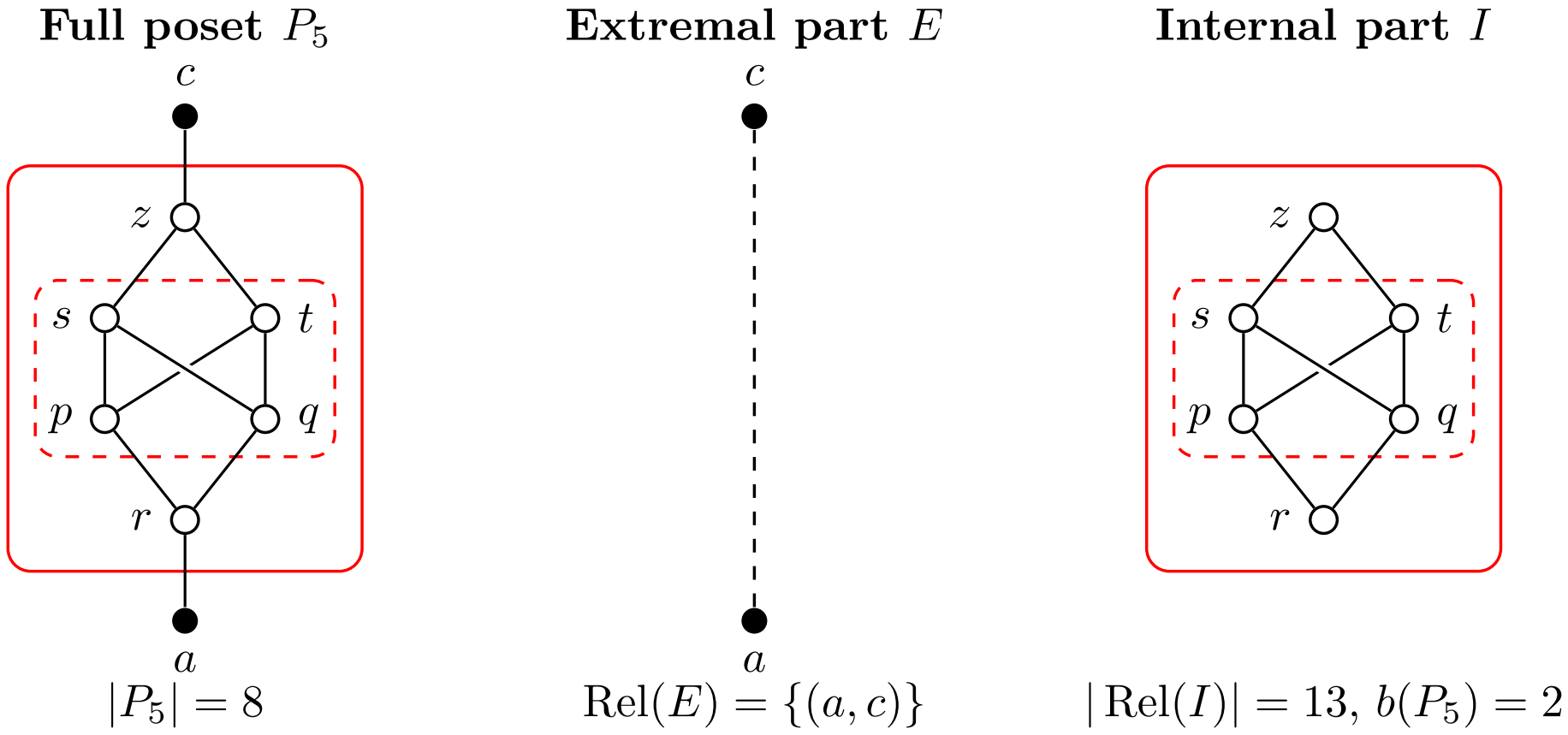
\par\medskip\noindent\textbf{1. List all internal strict relations.}\par\nobreak\smallskip\noindent
\[
\begin{aligned}
 \Rel(I)=\{&(r,p),(r,q),(r,s),(r,t),(r,z),\\
          &(p,s),(p,t),(p,z),(q,s),(q,t),(q,z),(s,z),(t,z)\}.
\end{aligned}
\]
The five relations not drawn as internal covers are $(r,s),(r,t),(r,z),(p,z),(q,z)$. In the full poset there are also six relations from $a$ into $I$, six from $I$ to $c$, and $(a,c)$. Hence $|\Rel(P_5)|=13+6+6+1=26$.

\par\medskip\noindent\textbf{2. Compute the vertex terms.}\par\nobreak\smallskip\noindent
\[
\begin{array}{c|rr|rr|r|r}
 v&d_{P_5}(v)&u_{P_5}(v)&d_I(v)&u_I(v)&\kappa_v&\eta(d_{P_5}(v),u_{P_5}(v))\\\hline
 r&1&6&0&5&0&5\\p&2&4&1&3&0&2\\q&2&4&1&3&0&2\\s&4&2&3&1&0&2\\t&4&2&3&1&0&2\\z&6&1&5&0&0&5
\end{array}
\]
Thus $\sum_I\eta=5+2+2+2+2+5=18$, with no balanced singleton.

\par\medskip\noindent\textbf{3. Count both nested balanced subsets.}\par\nobreak\smallskip\noindent
For every vertex of $I$, the outside sets are $\{a\}$ and $\{c\}$. For every vertex of $S=\{p,q,s,t\}$, they are $\{a,r\}$ and $\{z,c\}$. The counts are respectively $(1,1)$ and $(2,2)$. Therefore
\[
 \calB(P_5)=\{P_5,I,S\},\qquad B(P_5)=3,\qquad b(P_5)=2.
\]
This list is exhaustive: a proper balanced subset of $I$ must avoid its extrema $r,z$ and lie in $S$; a proper balanced subset of $S$ would have to avoid every vertex, since all four vertices are extremal in $S$. The chain of inclusions is
\[
 S\subsetneq I\subsetneq P_5.
\]
Both $S$ and $I$ contribute to $b(P_5)$. Selecting only a largest subset or only a disjoint subfamily would discard a required contribution.

\par\medskip\noindent\textbf{4. Compute the index.}\par\nobreak\smallskip\noindent
\[
\begin{array}{r r r r r r r|r}
 |\Rel(E)|&-|P_5|&2C_{P_5}&-1&\sum_I\eta&-|\Rel(I)|&2b(P_5)&\ind\g_A(P_5)\\\hline
 1&-8&2&-1&18&-13&4&3
\end{array}
\]
The height-two expression contributes $12$, and the internal correction is $-13+4=-9$. Consequently,
\[
 \ind\g_A(P_5)=1-8+2-1+18-13+2\cdot2=3.
\]
The extrema have degree pairs $(0,7)$ and $(7,0)$. Together with the table they give $\sum|d-u|=32$, so the original formula gives $32-8-26+2\cdot3-1=3$ as well.
\end{example}

\subsection{Comparison with the nilpotent formula}\label{sec:priorcomparison}
Let $\g^{\prec}(P)=\Span\{E_{xy}:x<y\}$ be the strictly upper triangular Lie poset algebra. The theorem of Coll, Mayers, and Russoniello (2020) \cite[Theorem 4]{CMR} states that
\[
 \ind\g^{\prec}(P)=|\Rel(P)|-2\sum_{q\in P}\min(d_P(q),u_P(q)).
\]
Because $\sum_q(d_P(q)+u_P(q))=2|\Rel(P)|$, it follows that
\[
 \ind\g^{\prec}(P)=\sum_q|d_P(q)-u_P(q)|-|\Rel(P)|.
\]
Thus Theorem~\ref{thm:main} can also be written, for nonempty $P$, as
\begin{equation}\label{eq:nilcomparison}
 \ind\g_A(P)=\ind\g^{\prec}(P)-|P|+2B(P)-1.
\end{equation}
Equation~\eqref{eq:nilcomparison} gives the change in index caused by adjoining trace-zero diagonal matrices. The nilpotent formula is used here for comparison, not in the proof. The full nilradical of $\g(P)$ also contains central diagonal matrices, so it is larger than $\g^{\prec}(P)$.

\subsection{Worked examples}
\begin{example}[Antichains and chains]\label{ex:chains}
Let $n\geq1$. For an $n$-element antichain, the members of $\calB(P)$ are precisely its $n$ singletons. Theorem~\ref{thm:main} gives $\ind\g_A(P)=n-1$.

For the chain $C_n=\{1<\cdots<n\}$, autonomy forces each balanced connected subset to be an interval. An interval $[i,j]$ is balanced exactly when its $i-1$ outside predecessors equal its $n-j$ outside successors. The members are therefore the centered intervals of sizes $n,n-2,n-4,\ldots$, and $B(C_n)=\lceil n/2\rceil$. Substitution yields
\[
 \ind\g_A(C_n)=\left\lfloor\frac{n-1}{2}\right\rfloor.
\]
In particular, for $C_6$ (Figure~\ref{fig:balance}) the balanced subsets are $\{1,\ldots,6\}$, $\{2,3,4,5\}$, and $\{3,4\}$. Since $\sum|d-u|=18$ and $|\Rel(C_6)|=15$, the index is
\[
 18-6-15+2\cdot3-1=2.
\]
Here the two proper nontrivial subsets are nested. Both must be counted in $b(C_6)=2$.
\end{example}

\begin{example}[An unbalanced outer layer]
For the poset $a<x<\{b,c\}$, the interior is $\{x\}$ and $d_P(x)-u_P(x)=-1$. Thus there is no proper connected balanced subset and $B(P)=1$. The poset has four vertices, five strict relations, and $\sum_q|d_P(q)-u_P(q)|=8$. Formula~\eqref{eq:main} gives $8-4-5+2-1=0$. No equality of the outer predecessor and successor counts is required by the theorem.
\end{example}

\begin{remark}
If $P$ is the disjoint union of $c$ nonempty posets $P_i$, all four quantities in the full-incidence formula are additive. Hence
\[
 \ind\g_A(P)=\sum_{i=1}^c\ind\g_A(P_i)+c-1.
\]
This agrees with the sum formula of Coll and Mayers \cite[Theorem 7]{CM}.
\end{remark}

\begin{remark}[Frobenius criterion]
The recursion refines the condition that the index be zero. The two vertex sums and the integer $e$ in \eqref{eq:Jrec} are nonnegative, and the extremal comparability graph gives $|\Rel(E)|-|E|+C_P\geq0$. Thus \eqref{eq:Frec}, followed through the signed steps to their terminal set $K$, gives $F(P)\geq C_P+F(K)$. Together with \eqref{eq:Brec}, induction yields $\ind\g(P)=F(P)\geq B(P)$. Since $B(P)\geq1$ for nonempty $P$, Theorem~\ref{thm:main} shows that $\g_A(P)$ is Frobenius if and only if
\[
 B(P)=1\quad\text{and}\quad
 \sum_{q\in P}|d_P(q)-u_P(q)|=|P|+|\Rel(P)|-1.
\]
In particular, a Frobenius poset is connected and has no proper connected balanced subset.

\end{remark}

\section*{Declarations}
\noindent\textbf{Funding.} The author received no funding for this work.

\noindent\textbf{Competing interests.} The author declares no competing interests.

\end{document}